\documentclass[11pt]{article}
\usepackage[T1]{fontenc}
\usepackage{amsmath,amsthm}
\IfFileExists{newtxtext.sty}{%
  \usepackage{newtxtext}
  \usepackage{newtxmath}
}{%
  \usepackage{mathptmx,amssymb}
  \IfFileExists{t1lmtt.fd}{}{}
}
\usepackage[a4paper,margin=29mm,headheight=14pt]{geometry}
\usepackage{enumitem,needspace}
\usepackage[dvipsnames]{xcolor}
\ifdefined\XeTeXversion\else\ifdefined\directlua\else
  \usepackage[protrusion=true,expansion=false]{microtype}
\fi\fi
\definecolor{linkink}{RGB}{0,0,0}
\usepackage[hyperfootnotes=false,colorlinks=true,linkcolor=linkink,
 citecolor=linkink,urlcolor=linkink,breaklinks=true]{hyperref}
\hypersetup{pdftitle={Infinitely many closed geodesics on manifolds with finite fundamental group},
 pdfauthor={Zhiqi Chen, Shaoqiang Deng, Hui Zhang},
 pdfsubject={Closed geodesics and the topology of free loop spaces},
 pdfkeywords={closed geodesics, free loop spaces, length filtration, equivariant cohomology, loop reversal}}

\makeatletter
\newcommand\blfootnote[1]{%
  \begingroup
  \renewcommand\@makefntext[1]{\noindent\strut ##1}%
  \renewcommand\thefootnote{}\footnote{#1}%
  \addtocounter{footnote}{-1}%
  \endgroup}
\renewcommand\section{\@startsection{section}{1}{\z@}%
  {-3ex \@plus -1ex \@minus -.2ex}{1.7ex \@plus .2ex}%
  {\normalfont\large\bfseries\centering}}
\renewcommand{\@seccntformat}[1]{\csname the#1\endcsname.\quad}
\makeatother
\setlist{itemsep=0.25em,topsep=0.4em}
\setlist[enumerate,1]{label=\textup{(\arabic*)}}
\newtheorem{maintheorem}{Theorem}

\newtheorem{theorem}{Theorem}[section]
\newtheorem{proposition}[theorem]{Proposition}
\newtheorem{lemma}[theorem]{Lemma}

\theoremstyle{remark}
\newtheorem{remark}[theorem]{Remark}
\numberwithin{equation}{section}

\newcommand{\Z}{\mathbb Z}
\newcommand{\Q}{\mathbb Q}
\newcommand{\R}{\mathbb R}
\newcommand{\F}{\mathbb F}
\newcommand{\T}{\mathbb T}
\newcommand{\Lam}{\Lambda}
\newcommand{\Om}{\Omega}
\newcommand{\eps}{\epsilon}
\newcommand{\opp}{\bar\epsilon}
\newcommand{\sig}{\sigma}
\newcommand{\CL}{\mathsf C^{\rm L}}
\newcommand{\CR}{\mathsf C^{\rm R}}
\newcommand{\sA}{\mathsf A}
\newcommand{\sB}{\mathsf B}
\newcommand{\Path}{\mathcal P}
\newcommand{\prg}{\mathcal D}
\DeclareMathOperator{\im}{im}
\newcommand{\tor}{\mathrm{tor}}
\DeclareMathOperator{\rank}{rank}
\DeclareMathOperator{\ev}{ev}
\DeclareMathOperator{\ann}{Ann}
\DeclareMathOperator{\Pol}{Pol}

\title{\textbf{Infinitely many closed geodesics on manifolds
with finite fundamental group}}
\author{Zhiqi Chen, Shaoqiang Deng and Hui Zhang}
\date{}
\begin{document}
\raggedbottom
\clubpenalty=10000
\widowpenalty=10000
\displaywidowpenalty=10000
\pagestyle{myheadings}
\markboth{Z. Chen, S. Deng and H. Zhang}{Closed geodesics on manifolds with finite fundamental group}
\maketitle

\begin{abstract}
Let $M$ be a closed connected Riemannian manifold of dimension at least two whose
fundamental group is finite. We prove that $M$ carries infinitely many
geometrically distinct closed geodesics, that is, closed geodesics with
pairwise different images. By the theorems of Gromoll--Meyer and
Vigu\'e-Poirrier--Sullivan, together with known results in dimensions two
and three, the remaining case is that of a simply connected manifold of
dimension at least four whose rational cohomology ring is generated by a
single class. For such manifolds we prove two estimates for the filtration
of the free loop space by the square root of the energy, with coefficients
in the field with $p$ elements, $p$ any sufficiently large prime. First, a
relative cycle that bounds modulo the constant loops already bounds at a
level that exceeds its own by a constant independent of the dimension of
the cycle. Second, the critical level of each nonzero relative homology class
differs from a fixed multiple of its degree by a bounded amount. We combine these
estimates with the equivariant cohomology of the rotation action of the
cyclic group of order $p$ and with the involution that reverses the
direction of loops.%
\end{abstract}

\section{Introduction}\label{sec:intro}

Let $M$ be a closed connected Riemannian manifold. A classical theorem of
Lyusternik and Fet \cite{LF} states that $M$ carries a closed geodesic as
soon as $\dim M>0$. Throughout this paper closed geodesics are assumed to
be nonconstant. If $\gamma$ is a closed geodesic with period one and length
$L$, then for every positive integer $l$ the iterate
$\gamma^l(t)=\gamma(lt)$ is again a closed geodesic, and its energy is
$l^2L^2$. A single closed geodesic thus produces infinitely many critical
values of the energy functional, but all the geodesics obtained in this way
have the same image in $M$. Two closed geodesics are called
\emph{geometrically distinct} if their images are different.

It is natural to ask whether every closed Riemannian manifold of dimension
at least two carries infinitely many geometrically distinct closed
geodesics. A closed geodesic is \emph{prime} if it traverses its periodic
orbit exactly once; a prime closed geodesic may, of course, have
self-intersections. When counting images we may restrict our attention to
prime closed geodesics.

The answer to this question is closely tied to the topology of $M$. For
example, minimizing length in a nontrivial free homotopy class produces a
closed geodesic. When the fundamental group of $M$ is finite, however,
there are only finitely many such classes, and when $M$ is simply connected
every closed geodesic is freely homotopic to a constant loop. In this paper
we answer the question affirmatively for manifolds with finite fundamental
group.

\begin{maintheorem}\label{thm:main}
Let $M$ be a closed connected smooth manifold of dimension at least two
with finite fundamental group. Then every smooth Riemannian metric on $M$
has infinitely many prime closed geodesics with pairwise distinct images.
\end{maintheorem}

\subsection{Reductions}
It suffices to prove Theorem~\ref{thm:main} for simply connected
manifolds. To see this, suppose that two periodic geodesics of unit speed
have the same image. Cover the image of the first one by finitely many
compact embedded geodesic arcs. The preimages of these arcs under the
second geodesic are closed sets that cover a period interval, so one of
them contains an open interval. By the uniqueness of geodesics with given
initial data, the two geodesics then agree up to a translation of the
parameter and possibly a reversal of orientation. Now let
$\widetilde M\to M$ be a finite Riemannian covering. The preimage of an
oriented periodic orbit of the geodesic flow of $M$ consists of finitely
many periodic orbits on the unit tangent bundle of $\widetilde M$; this is
true even when a lift of the geodesic closes up only after several turns.
Consequently, if $M$ has only finitely many closed geodesic images, so does
its universal Riemannian covering, which is compact because $\pi_1(M)$ is
finite (see also \cite[p.~634]{VS} and \cite[\S11]{OAI}).

Let $M$ be simply connected, and denote by $\Lam M$ its free loop space.
Using Bott's iteration theory \cite{Bott} and the local Morse theory of
closed geodesics, Gromoll and Meyer \cite[Corollaries~1--2 and
Theorem~4]{GM} proved that Theorem~\ref{thm:main} holds whenever the
sequence
\[
                  \big(\dim_{\Q}H_j(\Lam M;\Q)\big)_{j\ge0}
\]
is unbounded. The reason is that if the critical circles of a prime closed
geodesic and of all its iterates are isolated, the sum of their local
Betti numbers in degree $j$ is bounded independently of $j$ for large $j$.
Vigu\'e-Poirrier and Sullivan \cite[pp.~633--634]{VS} showed that this
sequence is unbounded if and only if the rational cohomology algebra of $M$
needs at least two generators. Real coefficients could be used equally
well, since the dimension of $H^{>0}/(H^{>0})^2$ does not change under an
extension of the coefficient field.

We may therefore assume that $H^*(M;\Q)$ is generated by a single class.
Poincar\'e duality and the graded commutativity of the cup product then
give
\begin{equation}\label{eq:type}
 H^*(M;\Q)=\Q[x]/(x^{m+1}),\qquad d=|x|\ge2,\qquad n=\dim M=md,
\end{equation}
where $m=1$ if $d$ is odd, since then $x^2=-x^2$. A curious feature of this case is that, although $\Lam M$ has nonzero
rational homology in arbitrarily high degrees, each of its rational Betti
numbers in positive degrees is at most one (see Lemma~\ref{lem:pairs}).

For a $C^k$-generic Riemannian metric on a compact simply connected
manifold, $2\le k\le\infty$, the problem was solved by Rademacher
\cite[Theorem~1.3]{Rad}. The genericity assumption cannot simply be removed
by passing to a limit, since distinct closed geodesics may converge to
geodesics with the same image. For arbitrary Riemannian metrics on the
two-sphere the result is due to Franks \cite{Fr} and Bangert \cite{Ban}.
In \cite[Theorem~1.1 and Corollary~1.3]{OAI} the problem was solved for
every Riemannian metric on a standard sphere of dimension at least two
and, as a consequence, for closed three-manifolds. In our previous paper \cite[Theorem~1.1 and
Corollary~1.2]{CDZ} we proved the result for manifolds finitely covered by
a sphere, a complex or quaternionic projective space, or the Cayley plane.
In view of the classification of closed surfaces and the three-dimensional
result just mentioned, we assume from now on that $M$ is closed and simply
connected, satisfies \eqref{eq:type}, and has dimension $n\ge4$. Thus the
three-dimensional case of Theorem~\ref{thm:main} rests on \cite{OAI};
Remark~\ref{rem:S3} explains why the argument of the present paper does
not apply to $S^3$.

\subsection{Coefficients in a finite field and the length filtration}
The relation \eqref{eq:type} does not determine the cohomology algebra of
$M$ over a finite field. For example, let $M$ be the unit tangent sphere
bundle of $S^4$. Since the Euler number of $TS^4$ is two, multiplication by
the Euler class in the Gysin sequence of $S^3\to M\to S^4$ is the map
\[
 H^0(S^4;\Z)\ \xrightarrow{\ \cdot\,2\ }\ H^4(S^4;\Z)
\]
with respect to the oriented generators (see \cite[\S4.D]{Hat}). Hence $M$
is a simply connected rational homology seven-sphere with
$H^4(M;\Z)=\Z/2$. Over $\F_2$ the map above vanishes, and the cohomology
algebra of $M$ has generators in degrees three and four. Jones and McCleary
\cite[Theorem~1.2]{JM} obtained infinitely many geometrically distinct
closed geodesics whenever, for some prime $p$, the algebra $H^*(M;\F_p)$
needs at least two generators and the partial sums of the Betti numbers of
the based loop space over $\F_p$ grow at most polynomially. Their result
applies in particular to the manifold $T^1S^4=V_2(\R^5)$ above
\cite[Proposition~3.1 and \S3.3]{JM}.

We use a different property of the cohomology algebra: for all but
finitely many primes $p$, the relation \eqref{eq:type} remains true with
$\Q$ replaced by $\F_p$. We may therefore take $p$ as large as we like and,
in particular, assume that $p$ does not divide $2(m+1)$. To explain how
this is used we need some notation.

Let $\Lam M=H^1(\R/\Z,M)$ be the space of absolutely continuous loops with
square-integrable velocity, with the strong $H^1$ topology. For
$\gamma\in\Lam M$ put
\[
 \ell(\gamma)=\int_0^1|\dot\gamma(t)|\,dt,\qquad
 F(\gamma)=\left(\int_0^1|\dot\gamma(t)|^2\,dt\right)^{1/2},
 \qquad X_a=\{F<a\},\qquad X_\infty=\Lam M.
\]
Then $\ell(\gamma)\le F(\gamma)$, with equality if and only if $\gamma$ has
constant speed almost everywhere. We identify $M$ with the subspace of
constant loops. The positive critical values of $F$ are exactly the lengths
of the closed geodesics on $M$; a positive number that is not such a length
is called a \emph{regular value}.

The following result describes the homology of the pair $(\Lam M,M)$ with
respect to this filtration, and we believe it is of independent interest.
It makes no assumption on the number of closed geodesics.

\begin{maintheorem}\label{thm:filtration}
Suppose that $M$ is closed, simply connected, and satisfies
\eqref{eq:type}, with $n\ge4$. For every sufficiently large prime $p$ there
are finite constants $D_p,E_p\ge0$ and $\chi_p>0$ with the following
properties. Write
\[
 i_{a,j}:H_j(X_a,M;\F_p)\longrightarrow H_j(\Lam M,M;\F_p)
\]
for the map induced by inclusion. Then for every $a>0$ and $j\ge0$,
\begin{align}
 \ker i_{a,j}&\subset
 \ker\big(H_j(X_a,M;\F_p)\longrightarrow
               H_j(X_{a+D_p},M;\F_p)\big),\label{eq:death}\\
 i_{a,j}&=0\quad\text{if }a<\chi_p j-E_p,\qquad
 i_{a,j}\ \text{is onto if }a>\chi_p j+E_p.\label{eq:slope}
\end{align}
Moreover, there is a constant $C_1$ independent of $p$ such that
$\chi_p\le C_1$.
\end{maintheorem}

In words, \eqref{eq:death} says that a cycle in $(X_a,M)$ which is
homologous to zero in $(\Lam M,M)$ is already homologous to zero in
$(X_{a+D_p},M)$. By \eqref{eq:slope}, the critical value
\[
              c_F(\xi)=\inf\{a>0:\xi\in\im i_{a,j}\}
\]
of a nonzero class $\xi\in H_j(\Lam M,M;\F_p)$ satisfies
$|c_F(\xi)-\chi_pj|\le E_p$. The constants $D_p$ and $E_p$ may depend on
$p$, but not on $a$ or $j$.

The second property is usually called resonance. For spheres of dimension
greater than two it was proved over an arbitrary field by Hingston and
Rademacher \cite[Theorem~1.1]{HR}; their mean frequency is $1/\chi_p$ in our
notation. For $\mathbb CP^m$, $\mathbb HP^m$ and the Cayley plane ($m=2$),
Cieliebak, Oancea and Shelukhin \cite[Theorem~B]{COS} obtained resonance
when $m+1$ is prime and the characteristic of the field is $m+1$. We work
instead in characteristics that do not divide $m+1$; formula \eqref{eq:dn}
shows where this matters. As for \eqref{eq:death}, Block, Manin and
Weinberger \cite[Theorems~4.1(ii) and~5.1(ii)]{BMW} proved estimates that
depend on the dimension of the cycle; in the simplicial setting their
bounds for both based and free loops grow at most linearly with the
dimension. A bound independent of the dimension was obtained for spheres in
\cite[Theorem~6.1]{OAI}, and in \cite[Theorem~1.4]{CDZ} we proved both
estimates for simply connected compact rank-one symmetric spaces over
$\F_2$.

\subsection{Loop reversal and the idea of the proof}
We now explain how Theorem~\ref{thm:filtration} is applied to closed
geodesics. Let $R$ be the involution of $\Lam M$ defined by
$(R\gamma)(t)=\gamma(-t)$; clearly $R$ preserves every $X_a$. The role of
reversibility is visible already in dimension two: there are nonreversible
Finsler metrics on $S^2$ with only finitely many closed geodesic images
\cite{Kat,Zil}, whereas De Philippis, Marini, Mazzucchelli and Suhr
\cite[Theorem~1.5]{DMMS} proved that every reversible Finsler metric on
$S^2$ has infinitely many.

Let $V$ be a finite-dimensional vector space over a field of odd
characteristic, equipped with an involution, and let $V^+$ and $V^-$ be the
eigenspaces for $1$ and $-1$. We call
\[
                  \sig(V)=\dim V^+-\dim V^-\in\Z
\]
the \emph{trace} of the involution. Note that the difference is taken in
$\Z$; in particular, the trace may be a nonzero multiple of $p$. For a
regular value $a$, and also for $a=\infty$, put
\[
 b_a(q)=\sig H^q(X_a,M;\F_p),\qquad
 J_a(q)=b_a(q)-b_a(q-1),
\]
where the involution is induced by $R$ and groups in negative degrees are
zero. For the two elements of $\Z/2$ we use the notation
\begin{equation}\label{eq:parity}
            \eps\equiv d-1\pmod{2},\qquad \opp=1-\eps.
\end{equation}

Suppose that there are only finitely many prime closed geodesic images, and
let $\ell_1,\ldots,\ell_r$ be their lengths. Since $R$ interchanges the two
oriented critical circles belonging to a closed geodesic and its reverse,
the trace on the relative cohomology at a critical value is zero. This does
not mean that $b_a(q)$ stays constant when $a$ crosses that value: a class
of degree $q-1$ may disappear at the same value at which a class of degree
$q$ appears.

Reversal was used in \cite[\S\S8--10]{OAI} to compare a sublevel set with
its double. In \cite[Lemma~6.12 and Proposition~6.13]{CDZ} we used
equivariant cohomology over $\F_2$ for two commuting involutions, namely
reversal and translation by half a period. Here we consider instead the
action of the circle group by rotations. The rotation through $1/p$ fixes
the iterate $\gamma^l$ of a prime closed geodesic $\gamma$ if and only if
$p$ divides $l$. Moreover, reversal changes the signs of both the Euler
class and integration along the fiber in the Gysin sequence. It is this
last fact that leads us to the differences $J_a(q)$.

The two estimates of Theorem~\ref{thm:filtration} enter the proof as
follows. By \eqref{eq:death} and the local homology bound of
Lemma~\ref{lem:local}, the image of the restriction map from the whole loop
space has bounded codimension in $H^*(X_a,M;\F_p)$, uniformly in the
regular value $a$. In degrees of parity $\eps$ this codimension cannot
decrease when $a$ is replaced by $pa$, provided $pa$ is regular. We take an
interval on which the codimension is maximal and multiply its endpoints
repeatedly by $p$. This produces arbitrarily long intervals on which the
maximum is attained at every regular value, and we show that for any two
regular values $a<b$ in such an interval
\begin{equation}\label{eq:preview}
 \sum_{q\equiv\eps~\textnormal{mod}{~2}}|J_b(q)-J_a(q)|
 \ \le\ 2C_0\sum_{i=1}^r
           \#\{l\ge1:a<pl\ell_i<b\},
\end{equation}
where the sum on the left runs over the degrees $q$ of the same parity as
$d-1$. On the right, $l$ runs through the positive integers and $C_0$ is
independent of $p$. On the other hand, $J_\infty(q)$ is nonzero for all $q$ in an arithmetic
progression whose common difference $g$ does not depend on $p$. For
$\mathbb CP^2$, for instance, the cohomology groups in degrees $4j+2$ and
$4j+3$, $j\ge1$, are both one-dimensional, but $R$ acts on them with
opposite signs. Together with \eqref{eq:slope} and the bound on the
codimension, this shows that the left-hand side of \eqref{eq:preview} is at
least $(b-a)/(gC_1)-O_p(1)$, whereas the coefficient of $b-a$ on the
right-hand side is $(2C_0/p)\sum_i\ell_i^{-1}$. Choosing $p$ sufficiently
large and then letting $b-a$ tend to infinity, we reach a contradiction.

\subsection{Organization of the paper}
In Section~\ref{sec:comparison} we study the equivariant cohomology of two
sublevel sets whose levels differ by the factor $p$. In
Section~\ref{sec:variation} we prove Theorem~\ref{thm:main}, assuming
Theorem~\ref{thm:filtration} and Proposition~\ref{prop:global}; the latter
is proved in Sections~\ref{sec:ordinary} and~\ref{sec:lifts}.
Sections~\ref{sec:cuts} and~\ref{sec:bounded} deal with the homology of the
based loop space, and Theorem~\ref{thm:filtration} is proved in
Section~\ref{sec:free}. In the Appendix we prove a bound for the local
Betti numbers of the iterates of a closed geodesic.

\section{Equivariant cohomology of sublevel sets}\label{sec:comparison}

In this section $p$ is an odd prime, and we study how the cohomology of
$(X_a,M)$ is related to that of $(X_{pa},M)$. The main result is
Proposition~\ref{prop:monotone}.

Let $k=\F_p$ and $\T=\R/\Z$, and let $C_p\subset\T$ be the subgroup
generated by $1/p$. The circle $\T$ acts on $\Lam M$ by rotation,
$(\theta\gamma)(t)=\gamma(t+\theta)$. For a pair $Y=(Y_1,Y_0)$ of subspaces
invariant under $\T$ and $R$ we write
\[
 B^j(Y)=H^j(Y;k),\qquad A^j(Y)=H^j_{\T}(Y;k).
\]
Here the second group is the cohomology of the pair
$(E\T\times_{\T}Y_1,E\T\times_{\T}Y_0)$, where $E\T$ is a contractible free
$\T$-space. As usual, $A(Y)=\bigoplus_j A^j(Y)$ is a module over
$H^*(B\T;k)=k[u]$, where $B\T=E\T/\T$ and $u$ is the Euler class, of degree
two. By the rank of such a module we mean its dimension over $k(u)$ after
extension of scalars.

For $Y=(X_a,M)$, $0<a\le\infty$, we write $A_a^j$ and $B_a^j$ instead of
$A^j(Y)$ and $B^j(Y)$, and we put
\[
                 V_a^j=\im(B_\infty^j\longrightarrow B_a^j).
\]
Omitting the upper index means taking the direct sum over all degrees, and
a second lower index $\delta\in\Z/2$ means that only the degrees congruent
to $\delta$ modulo two are taken. For instance,
$B_{a,\eps}=\bigoplus_{q\equiv\eps\pmod{2}}B_a^q$.

\subsection{Reversal and the Gysin sequence}
We first consider the action induced by $R$. Since $R\theta R=-\theta$ for
$\theta\in\T$, the involution $R$ induces a map of the Borel construction
covering the map of $B\T$ induced by inversion. Concretely, one can take for
$E\T$ the unit sphere in $\mathbb C^\infty$, with $R$ acting on this factor
by complex conjugation. The corresponding complex line bundle is then
replaced by its dual, so $R^*u=-u$.

For a vector space $W$ with an involution, we denote by $W(-)$ the same
vector space with the negative of that involution. The Gysin sequence of the
principal circle bundle $E\T\times Y\to E\T\times_\T Y$ (see
\cite[\S4.D]{Hat}) gives a short exact sequence of vector spaces with
involution
\begin{equation}\label{eq:Gysin}
 0\longrightarrow A^j(Y)/uA^{j-2}(Y)\longrightarrow B^j(Y)
 \longrightarrow
 \big(\ker(u:A^{j-1}(Y)\to A^{j+1}(Y))\big)(-)\longrightarrow0 ,
\end{equation}
where we have used that $E\T\times Y$ is homotopy equivalent to $Y$. The
first map is the forgetful map and the second is integration along the
fiber. The sign in the last term reflects the fact that $R$ reverses the
orientation of the fibers.

\subsection{The subgroup of order \texorpdfstring{$p$}{p}}
Next consider the circle bundle
\[
              E\T\times_{C_p}Y\longrightarrow E\T\times_{\T}Y .
\]
When $Y$ is a point this is the bundle $BC_p\to B\T$. Since the
homomorphism $\T\to\T/C_p$ has degree $p$, its Euler class is $pu=0$ over
$k$, so by the Gysin sequence there is a class $s\in H^1(BC_p;k)$ whose
restriction to the fiber is a generator. The inclusion of the fiber
classifies the connected $p$-fold covering $\T\to\T/C_p$; in particular,
inversion maps $s$ to $-s$. Since $p$ is odd, $s^2=0$.

We denote the pullbacks of $s$ and $u$ by the same letters. Since $1$ and
$s$ restrict to a basis of the cohomology of each fiber, the Leray--Hirsch
theorem \cite[Theorem~4D.1]{Hat} and the exact sequence of the pair give
\begin{equation}\label{eq:LH}
             H^*_{C_p}(Y;k)=A(Y)\oplus sA(Y).
\end{equation}
In particular, $H^*(BC_p;k)=k[u]\otimes\Lambda(s)$. By \eqref{eq:LH}, the
quotient of $H^*_{C_p}(Y;k)$ by the image of multiplication by $s$ is
naturally isomorphic to $A(Y)$, and the isomorphism commutes with $R$. Now
suppose that $C_p$ acts trivially on $Y$. Then the Borel construction for
$C_p$ is just $BC_p\times Y$, and taking the same quotient we obtain
\begin{equation}\label{eq:fixed}
                         A(Y)\simeq B(Y)[u].
\end{equation}
Note that the action of $\T/C_p$ on $Y$ need not be trivial here.

\subsection{Localization}
We claim that if $Y$ is a pair of finite regular sublevel sets, or a finite
regular sublevel set relative to $M$, then
\begin{equation}\label{eq:localize}
 A(Y)[u^{-1}]\ \simeq\ A(Y^{C_p})[u^{-1}]
   \ \simeq\ B(Y^{C_p})[u,u^{-1}],
\end{equation}
where $Y^{C_p}$ is the pair of fixed point sets and the first isomorphism
is induced by restriction. We give the details, because a
finite-dimensional approximation of $\Lam M$ is compatible with the action
of $C_p$ but not with that of $\T$.

Choose $\rho$ smaller than both the convexity radius and the injectivity
radius of $M$. Let $b$ be slightly larger than the upper level under
consideration, and choose a multiple $N$ of $p$ with $b/\sqrt N<\rho$. By
the Cauchy--Schwarz inequality, if $F(\gamma)\le b$ then the restriction of
$\gamma$ to an interval of length $1/N$ has length less than $\rho$. Divide
$[0,1]$ into $N$ equal intervals. In each of them, replace the arc over a
concentric subinterval by the shortest geodesic joining its endpoints,
traversed with constant speed on that subinterval. Letting the subinterval
grow from the midpoint to the whole interval, we obtain a deformation that
commutes with $C_p$ and $R$ and does not increase the energy. It is
continuous in $H^1$: when a subinterval shrinks to a point, the energy of
the new arc is bounded by that of the arc it replaces and therefore tends
to zero, and in all other cases continuity follows from the continuity of
restriction and the smooth dependence of the shortest geodesic on its
endpoints.

Consequently we may compute $C_p$-equivariant cohomology on the space of
geodesic polygons, with the energy function
\[
 \Pol_N=\{(z_0,\ldots,z_{N-1})\in M^N:
                 \operatorname{dist}(z_i,z_{i+1})<\rho\},
 \qquad E_N=N\sum_i\operatorname{dist}(z_i,z_{i+1})^2 ,
\]
indices being taken modulo $N$. A polygon is a critical point if and only
if its incoming and outgoing velocities agree at each vertex. In the range
under consideration the closed sublevel sets are compact, and at a regular
value their boundaries are smooth. Using the gradient flow of an invariant
metric in a collar of the boundary, one sees that the open and the closed
sublevel sets at a regular value are equivariantly homotopy equivalent. In
particular, $B(Y)$ is finite-dimensional.

Let $U$ be an invariant tubular neighborhood of the fixed point set in such
a compact sublevel set, constructed with the help of an invariant collar
near the boundary. Since $p$ is prime, $C_p$ acts freely outside a smaller
neighborhood, so this compact complement can be covered by finitely many
invariant open sets $U_1,\ldots,U_h$, each of which consists of $p$
disjoint translates of a contractible slice. The restriction of $u$ to each
$U_i$ is zero in equivariant cohomology. Taking a relative lift of $u$ for
each $U_i$ and multiplying these lifts with an arbitrary class relative to
$U$, we obtain a class relative to $U\cup\bigcup_i U_i$, that is, relative
to the whole sublevel set. Hence $u^h$ annihilates the cohomology relative
to $U$. Since $U$ retracts equivariantly onto the fixed point set, this
proves the first isomorphism in \eqref{eq:localize} for $C_p$, after
inverting $u$. The case of pairs follows from the exact sequence of the
pair.

Returning to the loop spaces by the deformation above, we may divide both
sides by the image of multiplication by $s$, since restriction commutes
with this multiplication. Now \eqref{eq:LH} and \eqref{eq:fixed} give
\eqref{eq:localize}. Note that we have used only the invariance of the
subdivision under the finite group $C_p$.

Finally, the map $\psi_p(\gamma)(t)=\gamma(pt)$ commutes with $R$ and
satisfies $F(\psi_p\gamma)=pF(\gamma)$, and it maps $X_a$ homeomorphically
onto $X_{pa}^{C_p}$. Its inverse restricts a loop to $[0,1/p]$ and rescales
the parameter linearly.

\subsection{Critical levels and the comparison with \texorpdfstring{$pa$}{pa}}
For the rest of this section and in Section~\ref{sec:variation} we assume
that there are only finitely many prime closed geodesic images, and we
denote their lengths by $\ell_1,\ldots,\ell_r$; some of the $\ell_i$ may
coincide. For $c>0$ let $m(c)$ be the number of pairs $(i,l)$ such that
$1\le i\le r$, $l$ is a positive integer and $l\ell_i=c$. In this count the
two orientations of a closed geodesic are counted only once. We shall need
the following lemma.

\begin{lemma}\label{lem:local}
Let $a_-<a_+$ be positive regular values such that $[a_-,a_+]$ contains
exactly one critical value $c$, and put $Y=(X_{a_+},X_{a_-})$. Then
\[
              \sig(A^j(Y))=0\quad\text{for all }j,\qquad
              \dim_k B(Y)\le C_0 m(c),
\]
where the constant $C_0$ does not depend on $p$ or $c$.
\end{lemma}

\begin{proof}
The second assertion is proved in the Appendix. For the first, choose on
$\Pol_N$ a Riemannian metric invariant under the group generated by $C_p$
and $R$. The critical set of $E_N$ at the level $c^2$ consists of finitely
many disjoint circles, each corresponding to an oriented closed geodesic.
Each of these circles is invariant under $C_p$. None of them, however, is
invariant under $R$: otherwise we would have $\gamma(t)=\gamma(t_0-t)$ for
some $t_0$ and all $t$, and hence $\dot\gamma(t_0/2)=0$, which is
impossible.

For completeness we explain how to separate the contributions of these
circles when they are degenerate. Put $f=E_N$. Multiply the negative
gradient of $f$ by a smooth function of $f$ which equals one on the band
under consideration, is nonnegative, and vanishes outside a slightly larger
compact band. Let $\Phi_t$ be the flow of the resulting complete vector
field, and put $\Phi=\Phi_1$. We claim that for regular values $b<c^2<e$ of
$f$ sufficiently close to $c^2$, the sets
\begin{equation}\label{eq:lens}
     P=\{f\le e,\ f\circ\Phi\ge b\},\qquad
     P^-=\{f\le e,\ f\circ\Phi=b\}
\end{equation}
are contained in any prescribed union of disjoint tubular neighborhoods of
the critical circles. Otherwise compactness would give a point outside
these neighborhoods with $f=f\circ\Phi=c^2$, which contradicts the strict
decrease of $f$ along nonconstant integral curves in the band. Having fixed
$e$, we may choose $b$ to be also a regular value of the restriction of
$f\circ\Phi$ to $\{f=e\}$; the two faces of $P$ then meet transversally.

Put $U=\{f\le e\}$ and $W=U\cap\{f\circ\Phi\le b\}$. Since both
$\{f\le b\}$ and $W$ are invariant under $\Phi_t$ for $t\ge0$, the
restriction $\Phi|_W$ is a homotopy inverse of the inclusion
$\{f\le b\}\to W$. Moreover, $U=P\cup W$ and $P\cap W=P^-$. Excision, using
an invariant collar of $P^-$ in $U$, identifies the cohomology of $(U,W)$
with that of $(P,P^-)$, and the same argument applies to the $C_p$-Borel
constructions. Deforming along the regular bands at the two ends, we obtain
the desired decomposition of the relative groups of $Y$ into contributions
of the individual critical circles, compatible with $R$.

Since $R$ interchanges these summands in pairs, the trace on
$H^j_{C_p}(Y;k)$ is zero. By \eqref{eq:LH}, and because $R^*s=-s$, this
trace equals $\sig(A^j(Y))-\sig(A^{j-1}(Y))$. The first assertion now
follows by induction on $j$.
\end{proof}

Let $a$ be a finite regular value. By \eqref{eq:Gysin}, $A_a/uA_a$ is
isomorphic to a subspace of $B_a$. Choosing homogeneous representatives of
a basis of this subspace, one sees by induction on the degree that they
generate $A_a$ as a $k[u]$-module; the same holds for a pair of finite
regular sublevel sets. Let $A_a^\tor$ be the torsion submodule of $A_a$. A
polynomial in $u$ with nonzero constant term acts injectively, as one sees
by looking at the component of lowest degree. Hence $A_a^\tor$ is
annihilated by a power of $u$ and is finite-dimensional over $k$. Put
\[
 t_{a,\delta}=\dim_k\big(A^\tor_{a,\delta}/uA^\tor_{a,\delta}\big),\qquad
 T(a)=\dim_k(B_{a,\eps}/V_{a,\eps}).
\]
Thus $T(a)$ is the codimension in $B_{a,\eps}$ of the subspace of classes
that extend to $\Lam M$, and $t_{a,\delta}$ is the number of cyclic torsion
summands of parity $\delta$. In particular, $A_{a,\delta}$ is free if and
only if $t_{a,\delta}=0$.

\begin{proposition}\label{prop:monotone}
Suppose that $A_{\infty,\eps}\to B_{\infty,\eps}$ is onto. If $pa$ is a
regular value, then
\begin{equation}\label{eq:monotone}
                      T(pa)\ge T(a)+t_{pa,\opp}.
\end{equation}
\end{proposition}

\begin{proof}
Since the $p$-th iterate of a closed geodesic of length $a$ has length
$pa$, the value $a$ is regular as well. By \eqref{eq:localize} and the
properties of $\psi_p$,
\[
              \rank_{k[u]} A_{pa,\delta}=\dim B_{a,\delta}.
\]
On each cyclic torsion summand, the kernel and the cokernel of
multiplication by $u$ have the same dimension. Summing the dimensions in
\eqref{eq:Gysin} over the degrees of parity $\eps$, we therefore obtain
\begin{equation}\label{eq:rank}
       \dim B_{pa,\eps}=\dim B_{a,\eps}+t_{pa,\eps}+t_{pa,\opp}.
\end{equation}

Now let $W=\im(A_{\infty,\eps}\to A_{pa,\eps})$. Since $k[u]$ is a
principal ideal domain, $W$ is finitely generated. By the hypothesis of the
proposition, the forgetful map sends $W$ onto $V_{pa,\eps}$, and it
vanishes on $uW$. The structure theorem for finitely generated modules over
a principal ideal domain and the inclusion
$\ker(u|_W)\subset\ker(u|_{A_{pa,\eps}})$ therefore give
\[
 \dim V_{pa,\eps}\le\dim(W/uW)
       =\rank_{k[u]} W+\dim\ker(u|_W)
       \le\rank_{k[u]} W+t_{pa,\eps}.
\]
It remains to bound the rank of $W$. Restricting to the fixed point sets of
$C_p$ and using $\psi_p$ and \eqref{eq:fixed}, we obtain a commutative
diagram
\[
 \begin{array}{ccc}
 A_{\infty,\eps}&\longrightarrow&A_{pa,\eps}\\
 \downarrow&&\downarrow\\
 B_{\infty,\eps}[u]&\longrightarrow&B_{a,\eps}[u].
 \end{array}
\]
The lower map is ordinary restriction, extended $k[u]$-linearly, and by
\eqref{eq:localize} the right vertical map becomes injective after $u$ is
inverted. Hence $\rank_{k[u]}W\le\dim V_{a,\eps}$. Note that on the whole
loop space we have used only the naturality of restriction. Combining these
inequalities with \eqref{eq:rank}, we obtain \eqref{eq:monotone}.
\end{proof}

\section{Proof of Theorem~\ref{thm:main}}\label{sec:variation}

We need the following result about the cohomology of the whole loop space;
its proof is given in Section~\ref{sec:lifts}.

\begin{proposition}\label{prop:global}
Under the hypotheses of Theorem~\ref{thm:filtration}, the following holds
for every sufficiently large prime $p$. The forgetful map
$A_{\infty,\eps}\to B_{\infty,\eps}$ is onto, and there is an arithmetic
progression $\prg$ of positive degrees of parity $\eps$, independent of
$p$, such that
\begin{equation}\label{eq:gap}
                       |J_\infty(q)|\ge1\qquad(q\in\prg).
\end{equation}
\end{proposition}

We now study how $J_a(q)$ changes when $a$ crosses a critical value. For
convenience we write $\tau_a(j)=\sig(A_a^j)$.

\begin{proposition}\label{prop:var}
Let $a<b$ be regular values, and suppose that $A_{x,\opp}$ is torsion-free
over $k[u]$ for every regular value $x\in[a,b]$. Then \eqref{eq:preview}
holds.
\end{proposition}

\begin{proof}
Let $\omega_x(j)=\sig(\ker(u:A_x^j\to A_x^{j+2}))$. Recall that $R$ changes
the sign of $u$. Hence the trace on the image of $u$ in degree $j$ is
$-\tau_x(j-2)+\omega_x(j-2)$, and the trace on the last term of
\eqref{eq:Gysin} is $-\omega_x(j-1)$. Since the dimensions of the two
eigenspaces are additive in exact sequences, we get
\[
 b_x(j)=\tau_x(j)+\tau_x(j-2)-\omega_x(j-2)-\omega_x(j-1).
\]
Let $q\equiv\eps\pmod{2}$. By our hypothesis,
$\omega_x(q-1)=\omega_x(q-3)=0$. If we subtract the identity for $j=q-1$
from the identity for $j=q$, the terms involving $\omega_x(q-2)$ cancel,
and we obtain
\begin{equation}\label{eq:J}
       J_x(q)=\tau_x(q)-\tau_x(q-1)+\tau_x(q-2)-\tau_x(q-3).
\end{equation}

Fix a critical value $c\in(a,b)$, and choose regular values
$a\le a_-<c<a_+\le b$ such that $[a_-,a_+]$ contains no other critical
value. Write $X_\pm=X_{a_\pm}$, and use the same subscripts for the
corresponding groups and traces. Put $L=A(X_+,X_-)$, and let $K$ and $Q$ be
the kernel and the cokernel of $A_+\to A_-$. The exact sequence of the
triple $(X_+,X_-,M)$ gives
\[
             0\longrightarrow Q^{j-1}\longrightarrow L^j
                         \longrightarrow K^j\longrightarrow0.
\]
By Lemma~\ref{lem:local}, $\sig(L^j)=0$. Hence $\sig(Q^{j-1})=-\sig(K^j)$
and
\[
 \tau_+(j)-\tau_-(j)=\sig(K^j)-\sig(Q^j)=\sig(K^j)+\sig(K^{j+1}).
\]
Substituting this in \eqref{eq:J}, we find
\begin{equation}\label{eq:jump}
              J_+(q)-J_-(q)=\sig(K^{q+1})-\sig(K^{q-3}).
\end{equation}
Both $q+1$ and $q-3$ have parity $\opp$. Since $K_{\opp}$ is a submodule of
the finitely generated free module $A_{+,\opp}$, it is free; in
particular, multiplication by $u^2$ is an injection of $K^{q-3}$ into
$K^{q+1}$ that commutes with $R$. The right-hand side of \eqref{eq:jump}
is therefore the trace on the corresponding quotient, and it follows that
\[
 \sum_{q\equiv\eps\pmod{2}} |J_+(q)-J_-(q)|
 \le \dim_k(K_{\opp}/u^2K_{\opp})
 =2\rank_{k[u]}K_{\opp}\le 2\rank_{k[u]}L_{\opp}.
\]

We claim that the last expression is at most $2C_0m(c/p)$. Indeed, the
values $a_-/p$ and $a_+/p$ are regular, since the $p$-th iterate of a
closed geodesic of length $l$ has length $pl$. Applying \eqref{eq:localize}
to the pair $(X_+,X_-)$ and identifying its fixed point set by means of
$\psi_p$, we obtain
\begin{equation}\label{eq:dividedlevels}
 \rank_{k[u]} L_{\opp}
    =\sum_{j\equiv\opp\pmod{2}}
        \dim_k H^j(X_{a_+/p},X_{a_-/p};k).
\end{equation}
For the same reason, $c/p$ is the only possible critical value in
$(a_-/p,a_+/p)$. If $c/p$ is regular, all the groups on the right-hand side
vanish by deformation; otherwise their total dimension is at most
$C_0m(c/p)$ by Lemma~\ref{lem:local}. This proves the claim.

On an interval consisting of regular values, deformation preserves the
action of $R$ in ordinary cohomology. It remains to sum the inequalities
above over the critical values $c\in(a,b)$, observing that each pair
$(i,l)$ counted in $m(c/p)$ satisfies $pl\ell_i=c$. The triangle
inequality gives \eqref{eq:preview}.
\end{proof}

\begin{proof}[Proof of Theorem~\ref{thm:main}]
Suppose, to the contrary, that the prime closed geodesics have only
finitely many images, with lengths $\ell_1,\ldots,\ell_r$ as above. Let $g$
be the common difference of the progression $\prg$ in
Proposition~\ref{prop:global}. Since $g$ does not depend on $p$, we can
choose an odd prime $p$ for which Theorem~\ref{thm:filtration} and
Proposition~\ref{prop:global} hold and
\begin{equation}\label{eq:choose}
                 \frac{2C_0}{p}\sum_{i=1}^r\frac1{\ell_i}
                           <\frac1{gC_1}.
\end{equation}
We fix such a $p$. In what follows the constants implicit in $O_p(1)$ may
depend on $p$, on the metric and on the finitely many geodesics above, but
not on the intervals under consideration.

We first show that $T(a)$ is bounded. Given a regular value $a$, choose a
regular value $a'$ with $a+D_p<a'<a+D_p+1$. By duality over $k$, $V_a$ is
the annihilator of the kernel of $H_*(X_a,M;k)\to H_*(\Lam M,M;k)$. By
\eqref{eq:death}, this kernel coincides with that of
$H_*(X_a,M;k)\to H_*(X_{a'},M;k)$. The exact sequence of the triple
$(X_{a'},X_a,M)$ and Lemma~\ref{lem:local} now give
\begin{equation}\label{eq:error}
        \dim(B_a/V_a)\le \dim H_*(X_{a'},X_a;k)
           \le C_0\sum_{i=1}^r\left(1+\frac{D_p+1}{\ell_i}\right),
\end{equation}
which proves the claim.

Since $T$ takes nonnegative integer values and is constant between two
consecutive critical values, there is a bounded open interval $I$ of
regular values on which $T$ attains its maximum. Let $N$ be a positive
integer and $x$ a regular value in $p^NI$. Then $x/p,\ldots,x/p^N$ are
regular as well, and by Proposition~\ref{prop:global} we may apply
Proposition~\ref{prop:monotone} repeatedly to obtain
\[
       \max T\ \ge\ T(x)\ \ge\ T(x/p)\ \ge\ \cdots\
                       \ge\ T(x/p^N)=\max T.
\]
In particular $T(x)=T(x/p)$, so $t_{x,\opp}=0$; that is, $A_{x,\opp}$ is
torsion-free. This holds for every regular value $x$ in $p^NI$, even
though this interval may contain critical values.

Choose regular values $a$ and $b$ in the first and the last quarter of
$p^NI$, respectively. By Proposition~\ref{prop:var},
\begin{equation}\label{eq:upper}
 \sum_{q\equiv\eps\pmod{2}}|J_b(q)-J_a(q)|
 \le 2C_0r+\frac{2C_0(b-a)}p\sum_{i=1}^r\ell_i^{-1}.
\end{equation}
On the other hand, consider the integers $q\in\prg$ with
\[
               \frac{a+E_p}{\chi_p}+1<q<
               \frac{b-E_p}{\chi_p}.
\]
For such $q$ we have $a<\chi_p(q-1)-E_p$ and $b>\chi_pq+E_p$, so by duality
\eqref{eq:slope} gives $V_a^j=0$ and $V_b^j\simeq B_\infty^j$ for $j=q-1,q$.
The latter isomorphisms commute with $R$. Thus, if $J_b(q)-J_a(q)$ is
computed on the subspaces $V$ alone, the result is $J_\infty(q)$. For
$x=a,b$ the absolute value of the trace on $B_x^j/V_x^j$ is at most
$\dim(B_x^j/V_x^j)$. Since all these $q$ have the same parity, no degree
occurs in two of the pairs $(q-1,q)$, and so the sum of the errors is
bounded by \eqref{eq:error} at the two ends of the interval. Counting the
terms of $\prg$ in the range above and using \eqref{eq:gap}, we see that
the left-hand side of \eqref{eq:upper} is at least
\[
                   \frac{b-a}{g\chi_p}-O_p(1)
                \ \ge\ \frac{b-a}{gC_1}-O_p(1).
\]
As $N\to\infty$ we have $b-a\to\infty$, and in view of \eqref{eq:choose}
this contradicts \eqref{eq:upper}. This completes the proof of
Theorem~\ref{thm:main}.
\end{proof}

\section{Homology of the based and free loop spaces}\label{sec:ordinary}

From now on we drop the assumption on the number of prime closed
geodesics. We begin by computing the cohomology groups that occur in
Proposition~\ref{prop:global}.

After multiplying the generator in \eqref{eq:type} by a suitable integer,
we may assume that it is the image of a class $\widetilde x\in H^d(M;\Z)$.
For $1\le i\le m$, the class $\widetilde x^i$ generates a subgroup of finite
index in $H^{id}(M;\Z)$ modulo torsion. Let $p$ be a prime that divides
neither these indices nor the order of the torsion subgroup of $H^*(M;\Z)$,
and assume that $p\nmid2(m+1)$. By the universal coefficient theorem,
\begin{equation}\label{eq:ring}
             H^*(M;K)=K[x]/(x^{m+1}),\quad |x|=d,
             \qquad K=\Q\ \text{or}\ \F_p,
\end{equation}
where $x$ denotes the image of $\widetilde x$. Only finitely many primes
have been excluded.

Fix a point $o\in M$, and denote by $\Om$ and $\Path$ the spaces of loops
based at $o$ and of paths ending at $o$, respectively. All paths are of
class $H^1$ and are parametrized by $[0,1]$. When we concatenate two paths
we give each of them half of the time, unless we say otherwise. Any two such
divisions into positive intervals are homotopic; in particular, the
Pontryagin product on $H_*(\Om;K)$ is associative.

Put $\Path_{\rm all}=H^1([0,1],M)$ and consider the fibrations
\[
 \begin{array}{rclcl}
 \Om &\longrightarrow& \Path &\xrightarrow{\ \pi_0\ }& M,\\
 \Om &\longrightarrow& \Path_{\rm all}
             &\xrightarrow{\,(\ev_0,\ev_1)\,}& M\times M ,
 \end{array}
\]
where $\ev_t$ is evaluation at $t$ and $\pi_0=\ev_0|_{\Path}$. Contracting
a path towards its terminal point shows that $\Path$ is contractible and
that $\Path_{\rm all}$ deformation retracts onto the constant paths. The
pullback of the second fibration along the diagonal $M\to M\times M$ is the
free loop fibration, which has a section given by the constant loops.

For completeness we verify the homotopy lifting property for disks. Divide
the time interval of the homotopy into intervals so short that, within each
of them, the two positions of each moving endpoint can be joined by a
unique short minimizing geodesic. Attach these geodesics at the ends of the
given path. Give weight one to the old path and weight $r$ to an added arc
of length $r$, and divide the time in proportion to the weights; an arc of
length zero is omitted. The energy of an added arc tends to zero with $r$,
while the change of parameter of the old path is continuous in $H^1$.
Repeating this on successive intervals gives the required lift.

To compute the homology of the whole spaces one may equally well use
continuous paths. Indeed, for a compact family of such paths a sufficiently
fine common subdivision yields a continuous family of short geodesic
polygons, and joining corresponding points by short geodesics gives a
homotopy that is also continuous in $H^1$ on every $H^1$-continuous family.
Applying this to cycles and bounding chains, we see that the inclusion
induces isomorphisms in homology, also relative to the constant paths. For
loops the inclusion commutes with rotation and reversal, so a comparison of
the Borel fibrations gives the same conclusion for equivariant homology.

We use Serre spectral sequences, with the degree of the base written first
\cite[Theorems~1.3 and~1.14]{HatS}. Since the bases are simply connected,
the $E^2$-terms are tensor products over $K$. In homology and cohomology
$d_r$ has bidegree $(-r,r-1)$ and $(r,1-r)$, respectively. Recall that the
terms at infinity are the successive quotients of a filtration of the
homology or cohomology of the total space. In particular, if only one term
at infinity is nonzero in a given total degree, then the action of a map of
fibrations in that degree is determined by its action on that term.

To state the first lemma, put
\begin{equation}\label{eq:lambda}
          \lambda=
          \begin{cases} n-1 & (m=1),\\ n+d-2 &(m>1).\end{cases}
\end{equation}

\begin{lemma}\label{lem:based}
As an algebra under concatenation,
\begin{equation}\label{eq:pon}
 H_*(\Om;K)=
 \begin{cases}
 K[y], &m=1,\\
 \Lambda(v)\otimes K[y], &m>1,
 \end{cases}
       \qquad |y|=\lambda,\quad |v|=d-1.
\end{equation}
In the first line $K[y]$ denotes the associative algebra on one generator,
also when $|y|$ is odd. The generators are primitive for the homology
diagonal; that is, each of them, $w$ say, has coproduct
$w\otimes1+1\otimes w$.
\end{lemma}

\begin{proof}
Write $H=H_*(\Om;K)$, and let $a_i\in H_{id}(M;K)$ be dual to $x^i$. In the
homology spectral sequence of $\pi_0$ the nonzero columns of $E^2$ are
$a_i\otimes H$, $0\le i\le m$. The differentials commute, up to the usual
signs, with right multiplication by elements of $H$ and with cap product by
$x$. For the first assertion, consider the map $\Path\times\Om\to\Path$
over $M$ that attaches a loop at the terminal point of a path. The classes
of the second factor are permanent cycles in the product fibration, and the
assertion follows by taking exterior products with these classes and using
the product rule and naturality. The second assertion follows by dualizing
the Leibniz rule in cohomology, since $x$ supports no differential. As $x$
caps $a_i$ to $a_{i-1}$ for $i\ge1$, it suffices to know
$d_d(a_1\otimes1)$ in order to determine $d_d$.

If $m=1$, the only nonzero columns are $0$ and $n$. Since $\Path$ is
contractible, $d_n$ maps the last column isomorphically onto the
positive-degree part of the first, and this map is left multiplication by
$y=d_n(a_1\otimes1)$. Starting from $H_0=K$, we obtain the basis
$1,y,y^2,\ldots$.

Now suppose that $m>1$; then $d$ is even. Let $v=d_d(a_1\otimes1)$. With a
consistent choice of signs we have
\[
            d_d(a_i\otimes w)=a_{i-1}\otimes vw\qquad(i\ge1).
\]
Clearly $v\ne0$, since otherwise $a_1\otimes1$ would survive, and applying
$d_d^2=0$ to $a_2\otimes1$ gives $v^2=0$.

We prove by induction on $b$ that the elements $y^j$ and $vy^j$ of degree
$b$ form a basis of $H_b$, where $y$ will be defined when $b=\lambda$. The
assertion is clear for $b=0$, so suppose that it holds in degrees less
than $b$. A differential into $H_b$ can only come from one of the positions
\[
                       (id,b-id+1),\qquad 1\le i\le m.
\]
For $i>1$, $a_i\otimes y^j$ has a nonzero differential $d_d$ by the
inductive hypothesis in degree $b-(i-1)d$. For $i<m$,
$a_i\otimes vy^j$ is a $d_d$-boundary and its own $d_d$ vanishes. Hence the
only possibilities are
\[
        a_1\otimes y^j\quad (b=j\lambda+d-1),\qquad
        a_m\otimes vy^j\quad (b=(j+1)\lambda),
\]
and these two cases are mutually exclusive. In the first case, a
differential into $a_1\otimes y^j$ would require a fiber degree
$j\lambda-r+1$ with $d\le r\le n-d$; but the largest occupied degree below
$j\lambda$, if there is one, is $j\lambda-n+1$. In the second case no
differential enters the last column, and an earlier differential leaving the
indicated term would have its fiber degree strictly between
$j\lambda+d-1$ and $(j+1)\lambda$, which is also impossible. Since $\Path$
is contractible, in either case the differential in question must be an
isomorphism onto $H_b$, and in all other cases $H_b=0$. If we put
$y=d_n(a_m\otimes v)$ when $b=\lambda$, then
$d_n(a_m\otimes vy^j)=yy^j$ by the right action of $H$. This completes the
induction.

That the generators are primitive follows from degree considerations.
Indeed, when $m>1$ the only positive degree below $\lambda$ that occurs is
$d-1$, and $\lambda>2(d-1)$. Moreover, $\lambda$ is even, so the coproducts
of $vy$ and $yv$ have the same nonzero component $v\otimes y$. Since
$\dim H_{\lambda+d-1}=1$, it follows that $vy=yv$.
\end{proof}

We now turn to the free loop space. Put $\nu=n+d-2$, so that $\nu=\lambda$
if $m>1$ and $\nu=2\lambda$ if $m=1$.

\begin{lemma}\label{lem:pairs}
The positive degrees in which $H^*(\Lam M;K)$ is nonzero occur in disjoint
pairs $(q,q+1)$, and each of the corresponding groups is one-dimensional.
The lower degrees $q$ are
\begin{equation}\label{eq:list}
 \begin{array}{ll}
         id-1+j\nu,\quad 1\le i\le m,\ j\ge0,&d\ \text{even},\\
         j(n-1),\quad j\ge1,& d=n\ \text{odd}.
 \end{array}
\end{equation}
In particular, they all have parity $\eps$.
\end{lemma}

\begin{proof}
Let $X$ and $Z$ be the pullbacks of $x$ under the two projections
$M\times M\to M$. We first compute the differentials for the fibration
$(\ev_0,\ev_1)$ and then pull back along the diagonal.

\smallskip\noindent
\textit{Case 1: $m>1$.} Let $\alpha$ and $\beta_j$ be dual to $v$ and $y^j$,
respectively, with $\beta_0=1$. By Lemma~\ref{lem:based}, $\alpha\beta_j$
is dual to $vy^j$. It is convenient to work with the duals of the
individual powers, because $j!$ may vanish in $K$.

Fixing either endpoint gives a fibration with contractible total space, so
both coefficients of $d_d\alpha$ are nonzero. On the diagonal this
differential vanishes, because the free loop fibration has a section.
Moreover, by \eqref{eq:pon}, the cohomology of the fiber vanishes in degree
$j\lambda-d+1$. Thus, for some $c\in K^\times$,
\[
      d_d\alpha=c(X-Z),\qquad d_d\beta_j=0 .
\]
Put $C=K[X,Z]/(X^{m+1},Z^{m+1})$ and $S=\sum_{i=0}^m X^i Z^{m-i}$. Then
$\ann_C(X-Z)=SC$. Indeed, the $m+1$ elements $S,XS,\ldots,X^mS$ are linearly
independent and are annihilated by $X-Z$, while the cokernel of
multiplication by $X-Z$ has dimension $m+1$. It follows that $E_{d+1}$ is
the direct sum, over $j\ge0$, of
\[
       (C/(X-Z))\,\beta_j
          \quad\text{and}\quad
       S K[X]\,\alpha\beta_j .
\]

Let $j\ge1$. The largest odd fiber degree below $j\lambda$ is
$(j-1)\lambda+d-1=j\lambda-n+1$, so the first differential on $\beta_j$
that can be nonzero is $d_n$. Consider the element $S\alpha\beta_{j-1}$ in
column $n$. After $d_d$ it supports no further differential, because the
even fiber rows vanish beyond column $n$ and all odd columns are zero. For
the same reason, the only differential that can hit it is $d_n$ from
$\beta_j$. But its total degree is greater than $n$, and $\Path_{\rm all}$
has the homotopy type of $M$. Consequently
\[
                  d_n\beta_j=c_j S\alpha\beta_{j-1},
                       \qquad c_j\in K^\times .
\]
Note that this argument applies to every $j$, over the same field $K$.

By naturality, the classes $\beta_j$ on the diagonal survive to $E_n$,
since no differential enters column zero. The same holds for $\alpha$, by
its degree and the existence of the section. Together with $x$, these
classes generate the spectral sequence of the free loop fibration up to
this page. Setting $X=Z=x$, we get $S=(m+1)x^m$ and
\begin{equation}\label{eq:dn}
               d_n\beta_j=c_j(m+1)x^m\alpha\beta_{j-1}.
\end{equation}
By the choice of $K$, the coefficient on the right-hand side is nonzero.
Multiplication by $x$ or by $\alpha$ annihilates this expression, since
$x^{m+1}=0$ and $\alpha$ has odd degree, and there are no further
differentials. Apart from the unit, the surviving terms are
\[
             x^{i-1}\alpha\beta_j,\quad x^i\beta_j
                 \qquad(1\le i\le m,\ j\ge0),
\]
which give the first line of \eqref{eq:list}.

\smallskip\noindent
\textit{Case 2: $m=1$.} Let $\gamma_r$ be the class dual to $y^r$. For the
fibration over $M\times M$ we have
\[
       d_n\gamma_r=(a_r X+b_r Z)\gamma_{r-1}\qquad(r\ge1),
\]
where $a_r b_r\ne0$, as one sees by fixing either endpoint. The section over
the diagonal gives $b_1/a_1=-1$. Since $ZX=(-1)^nXZ$, the relation
$d_n^2\gamma_r=0$ gives $a_rb_{r-1}+(-1)^nb_ra_{r-1}=0$, that is,
\[
                    b_r/a_r=(-1)^{n+1}b_{r-1}/a_{r-1}\qquad(r\ge2).
\]
If $n$ is odd, all differentials on the diagonal vanish, and the pairs are
$\gamma_j,x\gamma_{j-1}$, $j\ge1$. If $n$ is even, the nonzero differentials
on the diagonal are exactly those on $\gamma_{2j}$, $j\ge1$, with
coefficients $2a_{2j}$, and the pairs are $\gamma_{2j+1},x\gamma_{2j}$,
$j\ge0$. In each of these lists, consecutive lower degrees differ by at
least two. This proves the lemma.
\end{proof}

\section{Proof of Proposition~\ref{prop:global}}\label{sec:lifts}

The first assertion of Proposition~\ref{prop:global} is a statement about
the lower member of each pair in Lemma~\ref{lem:pairs}. To prove it we use
the Gysin sequence with
coefficients in $S_p=\Z_{(p)}$, the ring of rational numbers whose
denominators are prime to $p$. The reason for this choice is that an
injective map between free $S_p$-modules of rank one may become zero after
reduction modulo $p$.

\begin{proof}[Proof of Proposition~\ref{prop:global}]
Put $L=\Lam M$, and denote the constant loop at $o$ also by $o$. We first
show that $H^j(L;S_p)$ is a free $S_p$-module and that
\begin{equation}\label{eq:reduce}
       H^j(L;S_p)\otimes_{S_p}\F_p\simeq H^j(L;\F_p).
\end{equation}
To begin with, $H_j(\Om;\Z)$ is finitely generated for every $j$. To see
this, consider column zero of the homology spectral sequence of
$\Path\to M$. In positive degrees this column is exhausted by incoming
differentials, whose domains are subquotients of groups of smaller fiber
degree, so the claim follows by induction. The evaluation fibration then
gives the same conclusion for $L$. Let $s_j$ be the number of $p$-primary
cyclic summands of $H_j(L;\Z)$, and put $s_{-1}=0$. By the universal
coefficient theorem, the Betti numbers of $L$ over $\F_p$ and over $\Q$ in
degree $j$ differ by $s_j+s_{j-1}$, and by Lemma~\ref{lem:pairs} this
difference is zero. Hence all $s_j$ vanish, which proves our claim.

Let $\rho:\T\times L\to L$ be the action by rotations, and put
$\Delta\xi=\int_{\T}\rho^*\xi$. Up to sign, $\Delta$ is dual to the
Batalin--Vilkovisky operator $z\mapsto\rho_*([\T]\times z)$. Clearly
$\Delta^2=0$, since the product of the two fundamental classes under
multiplication in $\T$ lies in $H_2(\T)=0$.

By a result of Kuribayashi, Naito, Wakatsuki and Yamaguchi \cite[p.~2627,
Definition~2.9, Remark~2.10 and Corollary~2.13]{KNWY}, a simply connected
closed manifold whose rational cohomology algebra has one generator is
BV-exact. This means that, on reduced rational loop homology, the kernel of
the operator above equals its image. Dually,
\begin{equation}\label{eq:BV}
          \ker\Delta=\im\Delta
              \quad\text{on }\ \widetilde H^*(L;\Q).
\end{equation}
Here $\widetilde H^*(L;\Q)=H^*(L,o;\Q)$, because $L$ is connected; at this
point we remove only the unit in degree zero.

It follows that, over $\Q$, the operator $\Delta$ maps the upper member of
each pair in \eqref{eq:list} isomorphically onto the lower one. Indeed, the
first lower member lies in the kernel of $\Delta$ and hence in its image.
For every later pair, the group just below the lower member is either zero
or an upper member on which $\Delta$ is already injective; since
$\Delta^2=0$, the assertion follows by induction from \eqref{eq:BV}.
Consequently, on $H^*(L,o;S_p)$ the kernel of $\Delta$ in parity $\opp$ is
a torsion module, and hence zero.

Write $\mathcal A^j=H^j_{\T}(L,o;S_p)$ and $\mathcal B^j=H^j(L,o;S_p)$, and
consider the Gysin sequence
\begin{equation}\label{eq:redGysin}
 \cdots\longrightarrow\mathcal A^{j-2}
 \xrightarrow{\ u\ }\mathcal A^j
 \xrightarrow{\ r\ }\mathcal B^j
 \xrightarrow{\ \pi_!\ }\mathcal A^{j-1}
 \xrightarrow{\ u\ }\mathcal A^{j+1}\longrightarrow\cdots .
\end{equation}
Since $o$ is a fixed point, this sequence is a direct summand of the
absolute one. We have $r\pi_!=\pm\Delta$. Indeed, pulling back the
principal bundle $E\T\times L\to E\T\times_{\T}L$ to its own total space
gives $(E\T\times L)\times\T$, the two maps being the projection and the
action; the identity then follows from the naturality of integration along
the fiber, the sign depending on the convention for the action.

Consequently, for $j\equiv\opp\pmod{2}$ the map $\pi_!$ is injective on
$\mathcal B^j$, and \eqref{eq:redGysin} gives
$\mathcal A^j=u\mathcal A^{j-2}$. Starting in negative degrees, we conclude
that $\mathcal A^j=0$ for all such $j$. Applying exactness once more, we
obtain
\[
                       r:\mathcal A^q\twoheadrightarrow\mathcal B^q
                             \qquad(q\equiv\eps\pmod{2}).
\]
Now let $\xi\in H^q(L,o;k)$ with $q\equiv\eps\pmod{2}$. By \eqref{eq:reduce}
we can lift $\xi$ to $\mathcal B^q$, and then, by the surjectivity just
proved, to $\mathcal A^q$. Reducing this element modulo $p$ gives an
equivariant lift of $\xi$, by the naturality of $r$. In particular, no
change-of-coefficients formula for equivariant cohomology is needed.

It remains to replace $o$ by $M$. Since $\T$ acts trivially on $M$, the
group $H^*_{\T}(M,o;k)=\widetilde H^*(M;k)[u]$ is concentrated in parity
$\opp$. Let $\xi\in H^q(L,M;k)$ with $q\equiv\eps\pmod{2}$, and lift the
image of $\xi$ in $H^q(L,o;k)$ as above. The equivariant exact sequence of
the triple $(L,M,o)$ shows that this lift comes from an element of
$H^q_{\T}(L,M;k)$. Forgetting the action gives back $\xi$, because the map
$H^q(L,M;k)\to H^q(L,o;k)$ is injective: the restriction to the constant
loops is split by $\ev_0^*$. This proves the first assertion.

We now determine the progression $\prg$. We always take $q-1,q>n$, so that,
by the splitting just mentioned, we may use the absolute groups in both
degrees.

Suppose first that $d$ is even and $d\ge4$, and take
\[
                          q=d-1+j\nu,\qquad j\ge1 .
\]
By Lemma~\ref{lem:pairs}, the group in degree $q$ is one-dimensional and
the group in degree $q-1$ is zero. The same argument applies when $d=n$ is
odd and $n\ge5$, with $q=j(n-1)$, $j\ge2$, because $n-1$ does not divide
two. In both cases $|J_\infty(q)|=1$.

Finally, suppose that $d=2$. Then $m\ge2$ and $\nu=2m$, and we have to
determine the action of $R$. Put $q=3+2mj$, $j\ge1$. In total degrees $q-1$
and $q$ the only $E_2$-terms of the evaluation fibration are, respectively,
\[
                 x\otimes\beta_j,\qquad
                 x\otimes\alpha\beta_j ,
\]
and both survive. Reversal fixes the initial point, and it acts on the
homology of the fiber by the antipode of the Pontryagin algebra; indeed, a
loop followed by its inverse can be contracted by retracing successively
shorter arcs. Hence $R$ maps the primitive elements $v$ and $y$ to $-v$ and
$-y$. Since $|y|$ is even and $vy=yv$, the signs of $R$ on $y^j$ and $vy^j$
are $(-1)^j$ and $(-1)^{j+1}$. These are also the signs on the dual
elements, and hence on the two groups in question, since each of these
groups has only one nonzero term at infinity. Thus
\[
            J_\infty(3+2mj)=(-1)^{j+1}-(-1)^j=2(-1)^{j+1}.
\]
In all cases the common difference, namely $\nu$ if $d$ is even and $n-1$
if $d$ is odd, does not depend on $p$. This proves the proposition.
\end{proof}

\begin{remark}\label{rem:S3}
For $S^3$ and $j\ge3$, the degrees $2j$ and $2j-1$ are both above the
dimension of the manifold. In the notation of Lemma~\ref{lem:pairs}, the
classes $\gamma_j$ and $x\gamma_{j-2}$ have signs $(-1)^j$ and
$(-1)^{j-2}$ under reversal. Hence $J_\infty(q)=0$ for every even
$q\ge6$. At $q=4$ the class $x$ restricts to the generator in degree
three on the constant loops, so the relative group in degree three
is zero. Reversal fixes $\gamma_2$, giving $J_\infty(4)=1$. Thus there is no infinite progression as in
\eqref{eq:gap}. This explains the use of \cite[Corollary~1.3]{OAI} in
dimension three.
\end{remark}

\section{A product formula for based loops}\label{sec:cuts}

We now turn to the proof of Theorem~\ref{thm:filtration}. In this section
we work with based loops and with the length $\ell$, which is additive under
concatenation. The coefficient field is $k=\F_p$, with $p$ as in
\eqref{eq:ring}. For two finite chains in $\Om$ we denote by $*$ their
signed shuffle product followed by concatenation. We say that a chain lies
\emph{below} $a$ if every path in its support has length less than $a$.

Suppose that a cycle of high dimension is homologous to zero. We would like
to reduce the search for a bounding chain to the same problem in finitely
many low dimensions. To do so we must keep track of the lengths of the
cycles that are used to restore the original dimension by multiplication.
The idea is to cut a loop into two parts and to evaluate, on one of them, a
cocycle that vanishes on all sufficiently short loops.

For the relation between cutting a loop at a return to its initial point,
the cohomology product and the length filtration, see Goresky and Hingston
\cite[\S9.1 and Propositions~9.4--9.5]{GH}. The compatibility of the
coproduct with the Pontryagin product on based loops was studied by
Cieliebak and Oancea \cite[Theorem~9.2]{CO}, and a lift to absolute
homology was constructed by Clivio \cite[Proposition~2.12]{Cl}. What we
need is the precise length at which a relation between two products is
realized by a chain. We use the construction of \cite[Theorem~5.4 and
Proposition~5.6]{OAI} and \cite[Lemmas~2.7, 2.12 and~2.16]{CDZ}, keeping
track of the signs over $k$.

Put $\Om^{\ell<a}=\{\gamma\in\Om:\ell(\gamma)<a\}$. For a nonzero class
$\xi\in H_j(\Om;k)$ let
\[
 c(\xi)=\inf\{a>0:\xi\in\im(H_j(\Om^{\ell<a};k)\to H_j(\Om;k))\}.
\]
This number is finite, since a cycle representing $\xi$ is a finite chain.
Clearly $c(h\xi)=c(\xi)$ for $h\in k^\times$. Put $c_0=0$ and $c_r=c(y^r)$
for $r\ge1$, and for $r\ge2$ let
\begin{equation}\label{eq:detector}
 z_r=\begin{cases}y^{r-1},&m=1,\\ vy^{r-1},&m>1,\end{cases}
 \qquad e_r=|z_r|=r\lambda+1-n,\qquad t_r=c(z_r).
\end{equation}
Then $e_r>0$ and
\begin{equation}\label{eq:prices}
                  c_{r-1}\le t_r,\qquad c_r\le t_r+c_1 .
\end{equation}
Indeed, for $m=1$ we have $c_{r-1}=t_r$. For $m>1$, by
Lemma~\ref{lem:based}, cap product with the class dual to $v$ maps
$vy^{r-1}$ to $y^{r-1}$ without enlarging the support. The second
inequality follows from the first, since $c_r\le c_1+c_{r-1}$ by
concatenation.

Let $\theta_r\in H^{e_r}(\Om;k)$ be the class dual to $z_r$. Since
sufficiently short loops can be contracted continuously within a normal
ball, and $e_r>0$, we have $t_r>0$. Fix $0<t<t_r$. We claim that $\theta_r$
can be represented by a normalized cocycle $\Theta$ which vanishes on every
chain in $\Om^{\ell<t}$. Indeed, the image of $H_{e_r}(\Om^{\ell<t};k)$ in
$H_{e_r}(\Om;k)$ is zero, for otherwise it would contain $z_r$, the latter
group being one-dimensional. The claim follows by duality and the exact
cohomology sequence of the pair.

Choose a diffeomorphism $\varphi$ of $M$, isotopic and sufficiently close to
the identity, such that $o'=\varphi(o)\ne o$; for instance, one can take the
flow, for a short time, of a vector field that does not vanish at $o$. Fix
an orientation of $M$, and orient the normal bundle of the graph $\Gamma$ of
$\varphi$ by $[(u_1,u_2)]\mapsto u_2-D\varphi(u_1)$. Let $\Upsilon$ be a
normalized relative cocycle representing the Thom class in
$H^n(M^2,M^2\setminus\Gamma;k)$ whose restriction to each oriented normal
disk is the local orientation class. Take a closed tube $K$ about $\Gamma$
contained in an open set $V$ that does not contain $(o,o)$. We may assume
that for $(z,w)\in\overline V$ the short geodesic $[z,w]$ is defined and
has length at most $\delta$, and that
\begin{equation}\label{eq:balls}
 \{w:(o,w)\in K\}\subset D_0\Subset D_1,\qquad
                 \{o\}\times\overline D_1\subset V ,
\end{equation}
where $D_0$ and $D_1$ are concentric coordinate balls centered at $o'$. The
advantage of using $\Gamma$ rather than the diagonal is that the point
class at $o'$ can be used in the path fibration.

For $\gamma\in\Om$ and $0\le s\le1$ put $z=\gamma(s)$ and define, whenever
the short arcs exist,
\[
     L(\gamma,s)=\gamma|_{[0,s]}\#[z,o],\qquad
     P(\gamma,s)=[o,z]\#\gamma|_{[s,1]} ,
\]
where $\#$ gives equal time to the two paths. Given a chain, take its
exterior product with the oriented interval on the right. Cap first with the
pullback of $\Upsilon$ under evaluation, and then with the pullback of
$\Theta$ under one of the two loops. Finally, map the resulting chain into
$\Om$ by the other loop. We denote the two operations obtained in this way
by $\CL$ and $\CR$, according to the following table.
\[
 \begin{array}{c|ccc}
 &\text{evaluation}&\text{tested loop}&\text{retained loop}\\ \hline
 \CL &(z,o)&L(\gamma,s)&P(\gamma,s)\\
 \CR &(o,z)&P(\gamma,s)&L(\gamma,s)
 \end{array}
\]
At both ends of the interval the evaluation is $(o,o)$, which does not lie
on $\Gamma$. We can therefore work with absolute chains in $\Om$, even when
the resulting chain has dimension zero.

\begin{lemma}[The cut square]\label{lem:square}
Fix $r\ge2$ and $0<t<t_r$, and put $l=r\lambda$ and $\kappa=2\delta+2$. On
any prescribed finite collection of chains and their faces the cuts can be
carried out simultaneously so that the following hold.
\begin{enumerate}
\item Both cuts lower the degree by $l$, satisfy
$\partial\mathsf C Z=(-1)^{l+1}\mathsf C\partial Z$ for the prescribed
chains $Z$, and take chains below $a$ to chains below $a-t+\kappa$.
\item If $X$ and $Y$ are cycles of degrees $j\ge l$ and $l$ lying below $a$
and $b$, respectively, then
\begin{equation}\label{eq:cut}
            \CR Y*X\ \sim\ (-1)^{j+1}Y*\CL X
                       \quad\text{below }a+b-t+\kappa ,
\end{equation}
where $\sim$ means that the difference is a boundary of a chain below the
indicated level.
\end{enumerate}
The cuts in the second assertion are the same as in the first.
\end{lemma}

\begin{proof}
We shall compare a cut at the end of $Y$ with a cut at the beginning of
$X$. First we describe the subdivisions to be used (compare
\cite[\S5]{OAI} and \cite[Lemmas~2.5--2.7]{CDZ}).

Let $\pi$ be the projection of singular chains onto the normalized complex,
obtained by dividing out the degenerate simplices, and let $\iota$ be the
natural Moore section. In dimension $q$, the map $\iota\pi$ is given by
\[
          (1-s_0d_1)(1-s_1d_2)\cdots(1-s_{q-1}d_q),
\]
where $d_i$ and $s_i$ denote the face and degeneracy operators and the last
factor acts first. By the simplicial identities, this product annihilates
the degeneracies and takes values in $\bigcap_{i=1}^q\ker d_i$. The latter
is a subcomplex, and the product differs from the identity by degenerate
terms. Hence $\iota$ is a chain map that preserves supports. Let
$\mathrm{Sd}$ be barycentric subdivision and $H_N$ the usual prism homotopy
from the identity to $\mathrm{Sd}^N$. Then $\pi H_N\iota$ is a homotopy from
the identity to $\pi\mathrm{Sd}^N\iota$ that does not enlarge supports.

We lift the factors by $\iota$ and subdivide them before forming shuffle
products, using the same subdivision each time a factor occurs; for the
parameters we use subdivided fundamental intervals. Recall that a shuffle is
given by a path of unit steps through the ordered vertices of the factors,
and that its sign is the sign of the corresponding permutation of the steps.
A repeated vertex in a degenerate factor gives a common degeneracy of all
the projections at the corresponding step, so the product is defined on
normalized chains. The same is true of the cap product with a normalized
cochain: either the face on which the cochain is evaluated contains the
repeated step, or the remaining face is degenerate.

For each evaluation map $e$ into $M^2$, we take the subdivision fine enough
with respect to the covering
\[
              e^{-1}V,\qquad e^{-1}(M^2\setminus K).
\]
Since $\Upsilon$ vanishes on $M^2\setminus K$, the first cap gives a chain
in $e^{-1}V$, and its boundary formula holds there because inclusion is
injective on chains. We can therefore perform the second cap and apply the
map given by the remaining loop. In defining $\CR$ we also subdivide with
respect to the covering $D_1$, $M\setminus\overline D_0$ in the variable
$z$; this will be used in Lemma~\ref{lem:scalar}.

Our convention is to evaluate a cochain of degree $b'$ on the front face
$[0,\ldots,b']$ and to keep the back face starting with the vertex $b'$.
Thus $\partial(\xi\cap C)=(-1)^{|\xi|}\xi\cap\partial C$ for a cocycle $\xi$.
The degrees of the two cocycles add up to $n+e_r=l+1$. The parameter
contributes one dimension, and the terms at its endpoints vanish because
both endpoints are mapped to $(o,o)$. Hence each operation lowers the
dimension by $l$, and $\partial\mathsf C=(-1)^{l+1}\mathsf C\partial$.

We now prove \eqref{eq:cut}. Take the product in the order
$X,Y,I_s,I_h$. For $\gamma$ and $\eta$ in the supports of $X$ and $Y$,
respectively, put $z=\gamma(s)$ and $w=\eta(h)$. After capping with the Thom
cocycle evaluated at $(z,w)$, evaluate $\Theta$ on the first of the
following loops, and use the second to map the chain into $\Om$:
\begin{align*}
 \sA&=\gamma|_{[0,s]}\#[z,w]\#\eta|_{[h,1]},\\
 \sB&=\eta|_{[0,h]}\#[w,z]\#\gamma|_{[s,1]} .
\end{align*}
In each loop we initially give the three pieces equal times.
These maps are continuous in $H^1$. Restriction followed by a linear change
of parameter is continuous even when an interval shrinks to a point, since
the energy of the rescaled part tends to zero. As $X$ and $Y$ are cycles, we
need only consider the four sides of the square.

The sides $s=1$ and $h=0$ contribute nothing. For $s=1$, both the
evaluation and $\sB$ are independent of $\gamma$. At most $e_r$ of the $j$
steps in the direction of $X$ can lie in the face on which $\Theta$ is
evaluated. Since $j\ge l>e_r$, at least one such step lies in the Thom face
or in the remaining face, and on that face the projection omitting $X$
factors through the affine degeneracy that identifies the two ends of the
step. Hence either the first cap vanishes or the remaining simplex is
degenerate. For $h=0$ the situation is the same, with $\eta$ in place of
$\gamma$, since $l>e_r$.

On the side $s=0$ we suppress the initial constant part of $\sA$, give
equal times to its other two parts, and give the three parts of $\sB$ the
times $(1/4,1/4,1/2)$. On the side $h=1$ we suppress the final constant part
of $\sA$, give equal times to its other two parts, and use the times
$(1/2,1/4,1/4)$ for $\sB$.

To justify this change of parameter, let $C$ denote, on either side, the
subdivided product of $X$, $Y$ and the remaining interval, in this order.
Multiply $C$ on the right by an interval $I_\tau$, and let the times vary
linearly from equal thirds to the values just given. The map $e=(z,w)$ does
not depend on $\tau$. Denote the two varying loops on the domain of the
first cap by $\widehat{\sA}$ and $\widehat{\sB}$, and put
\[
 H=\widehat{\sB}_*
       \big(\widehat{\sA}^{\,*}\Theta\cap
           (e^*\Upsilon\cap(C\times I_\tau))\big).
\]
Let $Q_0$ and $Q_1$ be the chains at the two ends of $I_\tau$, obtained
with the same subdivision of $C$. The ends of the other interval are
mapped to $(o,o)$ and contribute nothing after the first cap. Since
$|C|=j+l+1$, we have
\[
        \partial H=(-1)^{n+e_r+|C|}(Q_1-Q_0)
                   =(-1)^j(Q_1-Q_0).
\]
Only constant parts are suppressed. Hence this is a continuous homotopy in
$H^1$, and neither length depends on $\tau$.

For $s=0$ the two loops are now $P(\eta,h)$ and $L(\eta,h)\#\gamma$, and
both caps are independent of $X$. Thus, in a nonzero term, all the steps of
$X$ occur after the two faces used for the caps. Similarly, for $h=1$ the
loops are $L(\gamma,s)$ and $\eta\#P(\gamma,s)$, and all the steps of $Y$
occur after these faces. Omitting the steps of the uncut factor gives
exactly a shuffle for the corresponding cut of a single cycle, and
inserting them again into the remaining face gives all the product
shuffles, including those in which the parameter step lies in this face.
Up to a common boundary sign, we obtain
\[
 \begin{array}{c|c|c}
 \text{side}&\text{chain}&\text{exponent of }-1\\ \hline
 s=0 & \CR Y*X & j(l+1)\\
 h=1 & Y*\CL X & l+l(j-l).
 \end{array}
\]
Indeed, the product boundary sign is $(-1)^{j+l+1}$ on both sides. In the
first case we move $X$ past $Y$ and $I_h$; in the second we move $Y$ past
$I_s$ and then past the remaining chain, of dimension $j-l$. The two
exponents differ by $j$ modulo two, and moving one term to the other side
gives the sign $(-1)^{j+1}$ in \eqref{eq:cut}. The orientation of the left
slice of the Thom class has already been taken into account in $\CL$. The
uncut factors can be restored by the subdivision prisms.

It remains to estimate lengths. Put $a^*=a$ for a single cut and
$a^*=a+b$ for the square. At each point of the parameter space, the sum of
the lengths of the two loops is less than $a^*+2\delta$, because every
part of the given loops is traversed once and only two short arcs are
added. We must allow for the fact that the two faces in the cap product may
correspond to different points.

Choose the subdivisions so fine that, on each contributing product simplex,
the length of the loop on which $\Theta$ is evaluated varies by less than
one. By compactness, and by continuity on a slightly larger domain of short
arcs about $\overline V$, this can be done simultaneously for the finite
family of chains, their faces, the square and the homotopies above. If the
second cap is nonzero, some point of its face has length at least $t$, so
throughout the simplex this length is greater than $t-1$. The remaining
loop then has length less than $a^*-t+2\delta+1<a^*-t+\kappa$. The prisms
on the uncut factors preserve supports, so the estimate for a single cut
gives the same bound for them. This proves both assertions.
\end{proof}

Since $\Om$ is connected, the augmentation
$\operatorname{aug}(\sum_i a_i[\gamma_i])=\sum_i a_i$ identifies
$H_0(\Om;k)$ with $k$ and maps the constant loop to $1$. To apply
\eqref{eq:cut} we need the following lemma.

\begin{lemma}\label{lem:scalar}
Let $r\ge2$ and $0<t<t_r$, and let $Y$ be a cycle representing $y^r$. With
the choices of Lemma~\ref{lem:square}, $\operatorname{aug}(\CR Y)\ne0$ in
$k$.
\end{lemma}

\begin{proof}
Let $l=r\lambda$. Associate with $(\eta,h)$ the terminal part
$\eta|_{[h,1]}$, reparametrized linearly by $[0,1]$. The image of
$Y\times I_h$ under this map represents a class
\[
                   \zeta\in H_{l+1}(\Path,\Om;k).
\]
For $h=0$ we obtain $\eta$, and for $h=1$ the constant path. Since the
interval is the last factor, $\partial\zeta=(-1)^{l+1}y^r$. As $\Path$ is
contractible, the boundary map is an isomorphism, so by
Lemma~\ref{lem:based} the class $\zeta$ generates this one-dimensional
group. The subdivisions of Lemma~\ref{lem:square} do not change the
relative class.

We first show that the natural map
\begin{equation}\label{eq:edge}
 E:H_{l+1}(\Path,\Om;k)\longrightarrow
 H_{l+1}(\Path,\pi_0^{-1}(M\setminus D_0);k)
\end{equation}
is an isomorphism. Note that $o\notin\overline D_0$ by \eqref{eq:balls}.
For the first group the $E^2$-term of the relative Serre spectral sequence
is $H_i(M,o;k)\otimes H_j(\Om;k)$ \cite[p.~17]{HatS}. We claim that in total
degree $l+1$ the only nonzero term is the one with $(i,j)=(n,e_r)$. For
$m=1$ this is clear, since only column $n$ occurs. For $m>1$,
\eqref{eq:pon} shows that the possibilities are
\[
 \begin{array}{c|c}
       j & i=l+1-j\\ \hline
       a\lambda       &(r-a)\lambda+1\\
       a\lambda+d-1   &(r-a)\lambda+2-d
 \end{array}
 \qquad(a\ge0).
\]
The first row is impossible, since $\lambda\ge n$ and $H_1(M;k)=0$. In the
second row, $a=r-1$ gives $i=n$, while $a<r-1$ gives $i>n$ and $a>r-1$
gives $i\le0$. In particular, for $d=2$ and $a=r$ the column $i=0$ does not
occur in this relative spectral sequence.

Since the group to which the spectral sequence converges is
one-dimensional in this degree, the one-dimensional term at $(n,e_r)$
survives. For the second group in \eqref{eq:edge}, the homology of the base
pair $(M,M\setminus D_0)$ is concentrated in column $n$. The map $E$ takes
the fundamental class to the local orientation class and is the identity on
the fiber factor. It is therefore an isomorphism on the only remaining
terms, and hence on the groups in \eqref{eq:edge}.

Next we excise $\pi_0^{-1}(M\setminus D_1)$ from the second pair. Over $D_1$
the map
\[
        \xi\longmapsto\big(\pi_0\xi,[o,\pi_0\xi]\#\xi\big)
\]
is a fiber homotopy equivalence with $D_1\times\Om$; attaching the reverse
arc at the beginning gives a homotopy inverse, because the retraced arcs can
be contracted over each point of $D_1$. Denote by $\Psi$ the composition of
excision with this identification. Its target is
\[
 H_{l+1}\big(D_1\times\Om,(D_1\setminus D_0)\times\Om;k\big)
 \simeq H_n(D_1,D_1\setminus D_0;k)\otimes H_{e_r}(\Om;k).
\]
Since $\{o\}\times M$ meets $\Gamma$ transversally at $(o,o')$, the class
$\tau=[\Upsilon(o,\cdot)]$ generates $H^n(D_1,D_1\setminus D_0;k)$. Let
$a_0$ be the local homology class dual to $\tau$. By what we have just
shown, $\Psi E(\zeta)=h_0\,a_0\times z_r$ for some $h_0\in k^\times$.

We now compute the augmentation on the subdivided chain itself. Omit the
simplices whose projections under $\pi_0$ miss $\overline D_0$; they give
zero under the first cap. By the additional subdivision made in
Lemma~\ref{lem:square}, the remaining simplices lie over $D_1$. Their sum
represents the excised class, since the boundary terms coming from the
omitted simplices and the original relative boundary lie outside $D_0$.
Over $D_1$ the first cap evaluates the slice of $\Upsilon$ at the initial
point, and the second evaluates $\Theta$ on $[o,\eta(h)]\#\eta|_{[h,1]}$,
which is precisely the loop in the definition of $\Psi$. Since the
augmentation takes each remaining vertex to $1$, the two successive front
faces give the value of
$\tau\times\theta_r=\operatorname{pr}_1^*\tau\smile\operatorname{pr}_2^*\theta_r$
on the transported chain. Hence
\begin{equation}\label{eq:augmentation}
     \operatorname{aug}(\CR Y)
       =\pm\langle\tau\times\theta_r,\,\Psi E(\zeta)\rangle
       =\pm h_0\ne0 .
\end{equation}
This computation involves only the boundary of a single relative class. In
particular, no factor $r$ appears, and the assertion holds also when $p$
divides $r$.
\end{proof}

We now apply the two lemmas to the powers of $y$. Let $r\ge2$ and $s\ge1$,
and let $X$ and $Y$ be cycles representing $y^{r+s}$ and $y^r$,
respectively. By \eqref{eq:cut} and Lemma~\ref{lem:scalar},
$y^r[\CL X]$ is a nonzero multiple of $y^{r+s}$ in $H_*(\Om;k)$, and
therefore $[\CL X]$ is a nonzero multiple of $y^s$. Given $\eta>0$, choose
$X$ below $c_{r+s}+\eta$. By Lemma~\ref{lem:square},
$c_s\le c_{r+s}+\eta-t+\kappa$. Letting $\eta\to0$ and $t\uparrow t_r$, and
using \eqref{eq:prices} and concatenation, we obtain
\begin{equation}\label{eq:defect}
       c_r+c_s-c_1-\kappa
       \ \le\ t_r+c_s-\kappa
       \ \le\ c_{r+s}\ \le\ c_r+c_s
                   \qquad(r\ge2,\ s\ge1).
\end{equation}

By subadditivity, $\mu=\lim_{s\to\infty}c_s/s=\inf_{s\ge1}c_s/s$. For fixed
$r\ge2$, \eqref{eq:defect} gives by induction
$c_{hr}\ge hc_r-(h-1)(c_1+\kappa)$ for $h\ge1$. Dividing by $h$ and letting
$h\to\infty$, we obtain, including the trivial case $r=1$,
\begin{equation}\label{eq:slopebased}
                    r\mu\le c_r\le r\mu+c_1+\kappa
                    \qquad(r\ge1).
\end{equation}
For $m>1$ we also have $c_j\le c(vy^j)\le c_j+c(v)$. In the next section we
prove that $\mu>0$; the number $\chi_p$ in Theorem~\ref{thm:filtration}
will be $\mu/\lambda$.

\section{Filling estimates for based loops}\label{sec:bounded}

We begin with the relation between the length and the energy of a path.
Let $\eta>0$, and for a path $\gamma$ put
\[
        \sigma_\gamma(t)=
           \frac{\eta t+\int_0^t|\dot\gamma(s)|\,ds}
                {\eta+\ell(\gamma)} .
\]
Let $\sigma_{\gamma,s}=(1-s)\operatorname{id}+s\sigma_\gamma$ for
$0\le s\le1$. The homotopy $\gamma\mapsto\gamma\circ\sigma_{\gamma,s}^{-1}$
preserves the endpoints and the length, and it leaves the constant paths
fixed. For $s=1$ the speed is at most $\ell(\gamma)+\eta$. We claim that
the energy never exceeds its initial value during the homotopy. Writing
$v=|\dot\gamma|$ and $L=\ell(\gamma)$, the energy at time $s$ is
\begin{equation}\label{eq:speed}
                 \int_0^1
                 \frac{v^2}{1-s+s(\eta+v)/(\eta+L)}\,dt ,
\end{equation}
which is a convex function of $s$. With $f(v)=v^2/(\eta+v)$, the difference
between the energies at $s=0$ and $s=1$ is
\[
 \int_0^1(v-L)f(v)\,dt
       =\int_0^1(v-L)\big(f(v)-f(L)\big)\,dt\ge0 ,
\]
since $\int_0^1(v-L)\,dt=0$ and $f$ is increasing for $v\ge0$. This proves
the claim.

The homotopy is continuous in the strong $H^1$ topology. For convergent
sequences of paths and parameters, the changes of time converge uniformly,
and their derivatives converge in $L^2$ and have a common positive lower
bound locally. Hence the inverse functions and the reparametrized paths
converge uniformly. The integrands in \eqref{eq:speed} converge in measure
and are uniformly integrable, since the denominators are bounded away from
zero and the squared norms of the original velocities converge in $L^1$;
thus the energies converge. Using an isometric embedding of $M$ in a
Euclidean space, we see that the new derivatives are bounded in $L^2$. By
the uniform convergence of the paths, every weak limit is the derivative
of the limit path, and the convergence of the norms then gives strong
convergence.

Consider the loops of length less than a fixed number $L_0$. Apply the
homotopy above with $\eta=1$, followed by the chord deformation of
Section~\ref{sec:comparison}, with $N$ chosen so that $(L_0+1)/N<\rho/2$.
Neither deformation increases length, and the resulting polygons belong to
the compact subset of the based polygon space on which every edge has
length at most $\rho/2$. This compact set is contained in a finite
subcomplex of a locally finite triangulation of the polygon space.
Consequently, the image of $H_*(\Om^{\ell<L_0};k)$ in $H_*(\Om;k)$ is
finite-dimensional.

It follows at once that $\mu>0$: otherwise, by \eqref{eq:slopebased}, all
the powers $y^r$ could be represented below a fixed level. Put
$\chi_p=\mu/\lambda$. For $j=r\lambda$, the critical value of every nonzero
class of degree $j$ lies between $\chi_pj$ and $\chi_pj+c_1+\kappa$. For
$m>1$ the only other degrees that occur are $j=r\lambda+d-1$, and since
$c_r\le c(vy^r)\le c_r+c(v)$, it suffices to enlarge the error by
$c(v)+\chi_p(d-1)$. Each of these groups is one-dimensional. We have
therefore proved both assertions of \eqref{eq:slope} for based loops and
the length filtration.

Moreover, $\chi_p$ has an upper bound independent of $p$. By
Lemma~\ref{lem:based} over $\Q$, the group $H_\lambda(\Om;\Z)$ has rank
one. Choose an integral cycle representing a generator modulo torsion. By
the injectivity in the universal coefficient theorem, its reduction is
nonzero, and hence it generates $H_\lambda(\Om;\F_p)$ for every prime $p$
under consideration. If $L_*$ is the maximal length on this cycle, then
$\mu\le c_1\le L_*$, so we may take $C_1=L_*/\lambda$.

We shall use one more consequence of the polygon construction: for a fixed
dimension and a fixed $L_0$, all cycles below $L_0$ that are homologous to
zero in $\Om$ bound chains of uniformly bounded length. Indeed, in the
finite subcomplex above, choose cycles representing a basis of the kernel
of the map to the homology of $\Om$, and choose bounding chains for them in
$\Om$. After deformation, any given cycle differs from a suitable linear
combination of these cycles by a boundary in the finite subcomplex, and the
prisms of the two deformations give the assertion for the original cycle.

We now allow the level to vary (compare \cite[Theorem~4.1(ii)]{BMW} and
\cite[\S4]{OAI}).

\begin{lemma}\label{lem:fixeddegree}
For each $b\ge0$ there is a constant $\beta_b$ such that, for every $a>0$,
a $b$-cycle in $\Om$ which lies below $a$ and bounds in $\Om$ bounds a chain
below $a+\beta_b$.
\end{lemma}

\begin{proof}
Let $\pi_0:\Path\to M$ be as in Section~\ref{sec:ordinary}. Cover $M$ by
finitely many small strongly convex balls $U_i$, one of them centered at
$o$. For a nonempty intersection $U_I$ put $\Path_I=\pi_0^{-1}(U_I)$.
Choose a point of $U_I$ and a fixed path from $o$ to this point. Attaching
this path, followed by the short geodesic to the initial point, at the
beginning of a path in $\Path_I$ defines a map $\Path_I\to\Om$, and
attaching the reverse of the fixed path gives a homotopy inverse. The
homotopies are obtained by moving the initial point and contracting
retraced arcs. All these maps and homotopies increase length by a bounded
amount, uniformly for the finitely many intersections.

For $U_i$ we take the chosen point to be its center $u_i$, and we denote
the map by $f_i$; for the ball centered at $o$ we use the constant path. We
first observe that on $\Path_{\{i,j\}}$ the maps $f_i$ and $f_j$ are
homotopic with a bounded increase of length. Indeed, choose
$q\in U_i\cap U_j$, and let $x$ be the initial point of the given path.
Letting $x_s$ move from $x$ to $q$ along the short geodesic, replace
$[u_i,x]$ by
\[
                         [u_i,x_s]\#[x_s,x].
\]
In this way the attached path becomes a fixed path from $o$ to $q$
followed by $[q,x]$; we do the same for $j$. Since $M$ is simply connected,
the two fixed paths from $o$ to $q$ are homotopic with endpoints fixed, and
both the paths and the homotopy may be chosen polygonal and hence of
bounded length. Giving fixed positive times to the nonconstant pieces, and
inserting or removing only constant intervals, we obtain continuity in the
strong $H^1$ topology.

In this proof a chain is called \emph{bounded} if the lengths of its paths
are bounded by a constant that depends only on the dimension, the field,
the metric and the covering; in particular, the constant does not depend on
$a$ or on the given cycle. By Lemma~\ref{lem:based} and the homotopy
equivalence just described, in each fixed dimension we can choose finitely
many cycles representing a basis of the homology of $\Path_I$. Their linear
combinations are bounded representatives of all the classes in that
dimension.

We argue by induction on $b$. Suppose that the assertion holds in all
dimensions less than $b$. It then holds in these dimensions also for each
$\Path_I$, possibly with larger constants: map the cycle into $\Om$, take a
bounding chain there, map it back, and add the prism of the homotopy from
the composite map to the identity.

Consider the \v Cech double complex
\[
 \mathcal C_{l,h}=\bigoplus_{|I|=l+1} C_h(\Path_I^{\ell<a};k),
 \qquad d_{\rm tot}=\partial+\delta ,
\]
where $\delta$ is $(-1)^h$ times the alternating sum of the inclusions
obtained by omitting an index, and $\delta=0$ in column zero. Augment by the
sum of the inclusions in column zero, and by zero elsewhere. This gives a
quasi-isomorphism to the chains of $\Path^{\ell<a}$: for chains that are
small with respect to the covering, the augmented rows are exact on each
simplex, and subdivision gives the equivalence with small chains.

Let $Z$ be the given cycle, regarded as a chain in column zero over the
ball centered at $o$. The space $\Path^{\ell<a}$ is contractible by
truncation to terminal subpaths, so the image of $Z$ bounds there; for
$b=0$ we use $\operatorname{aug}Z=0$. Consequently $Z$ is the boundary of
a total chain whose components $A_l\in\mathcal C_{l,b+1-l}$,
$0\le l\le b+1$, satisfy
\begin{equation}\label{eq:cech}
        \partial A_0+\delta A_1=Z,\qquad
        \partial A_l+\delta A_{l+1}=0\quad(l\ge1),
\end{equation}
where $A_l=0$ for $l>b+1$. In the following replacements we work in the
double complex without a length bound and keep track of the level of
each chain separately.

We show, successively for $l=b+1,\ldots,2$, that $A_l$ can be made bounded
while the components of smaller index stay below $a+O_b(1)$. Suppose that
$A_{l+1}$ is already bounded, and put $h=b+1-l<b$. By induction in
dimension $h-1$, the cycle $\partial A_l=-\delta A_{l+1}$ bounds a bounded
chain $C_l$; for $h=0$ take $C_l=0$. Let $B_l$ be a bounded cycle
representing $[A_l-C_l]$. By induction in dimension $h$, there is a chain
$W_l$ below $a+O_b(1)$ with boundary $A_l-C_l-B_l$. Subtracting
$d_{\rm tot}W_l$ from the total chain replaces $A_l$ by $C_l+B_l$ and
changes only one other component, namely $A_{l-1}$.

For $l=1$ the chain $A_1$ has dimension $b$, and we cannot apply the
inductive hypothesis to a cycle of this dimension. We apply it only to
$\partial A_1=-\delta A_2$, obtaining a bounded chain $C_1'$ with this
boundary; take $C_1'=0$ if $b=0$. Then $Z_1=A_1-C_1'$ is a cycle on each
intersection. Let $f=\sum_i f_{i*}$ on column zero. The term of
$f\delta Z_1$ corresponding to $i<j$ is
$(-1)^b(f_{j*}-f_{i*})(Z_1)_{ij}$, so by the homotopies on the
intersections $f\delta Z_1$ bounds below $a+O_b(1)$. On the other hand, the
first identity in \eqref{eq:cech} gives
\[
           fZ=\partial(fA_0)+f\delta Z_1+f\delta C_1'.
\]
Removing the constant interval in $fZ$, we see that $Z$ is homologous below
$a+O_b(1)$ to the bounded cycle $f\delta C_1'$. This cycle is homologous to
zero in $\Om$, and hence it has a bounded filling by the fixed-level
argument preceding the lemma. This completes the induction, including the
case $b=0$.
\end{proof}

We now show that the constant can be chosen independently of the
dimension. Let $X$ be a $j$-cycle below $a$ which bounds in $\Om$. If
$j<2\lambda$, we apply Lemma~\ref{lem:fixeddegree}. Otherwise, write
\[
                  j=r\lambda+b,\qquad r\ge2,\quad 0\le b<\lambda .
\]
Take $0<\eta<\min(t_r,1/2)$ and $t=t_r-\eta$, and let $Y$ represent $y^r$
below $c_r+\eta$. Choose a chain $Z$ in $\Om$ with $\partial Z=X$, and
include it in the finite family before making the subdivisions of
Lemma~\ref{lem:square}. Then $\partial\CL Z=(-1)^{r\lambda+1}\CL X$; we
use $Z$ only to see that $\CL X$ is homologous to zero.

The cycle $\CL X$ has dimension $b$ and lies below $a-t_r+\eta+\kappa$. If
this number is not positive, the cycle is zero. Otherwise, by
Lemma~\ref{lem:fixeddegree}, it bounds with an increase of length of at
most $\beta_b$. Multiplying by $Y$ and using \eqref{eq:prices}, we see that
$Y*\CL X$ bounds below
\[
              a+c_r-t_r+2\eta+\kappa+\beta_b
              \ \le\ a+c_1+2\eta+\kappa+\beta_b .
\]
By \eqref{eq:cut}, the same holds for $\CR Y*X$.

Now $\CR Y$ lies below $c_1+2\eta+\kappa$, and its augmentation $u_0$ is
nonzero by \eqref{eq:augmentation}. Subtracting $u_0$ times the constant
loop, we obtain a zero-cycle that is homologous to zero, because $\Om$ is
connected. By Lemma~\ref{lem:fixeddegree}, this cycle bounds with a further
increase of at most $\beta_0$. Multiply the resulting chain by $X$, divide
by $u_0$, and remove the constant interval. Since we may take the maximum
of the levels of the successive homologies, it follows that $X$ bounds
below $a+D$, where
\begin{equation}\label{eq:uniform}
             D=c_1+\kappa+1+\max_{0\le b<2\lambda}\beta_b
\end{equation}
does not depend on $j$. Here we have used that $c_r-t_r\le c_1$ for every
$r\ge2$.

\section{Proof of Theorem~\ref{thm:filtration}}\label{sec:free}

\begin{proof}
For a space $Y$ of paths filtered by length, consider the following two
properties, where $D,E\ge0$ and $\chi>0$.
\begin{enumerate}[label=\textup{(P\arabic*)},ref=\textup{(P\arabic*)}]
\item\label{P1} A cycle below $a$ which bounds in $Y$ bounds a chain below
$a+D$.
\item\label{P2} In degree $j$, the map from the homology of the sublevel
set below $a$ to the homology of $Y$ is zero for $a<\chi j-E$ and onto for
$a>\chi j+E$.
\end{enumerate}
In Section~\ref{sec:bounded} we proved these properties for $\Om$, with
$\chi=\chi_p$. We shall show that they hold for $\Lam M$ with the same
$\chi$. For this we use the Mayer--Vietoris sequence, as in
\cite[\S3]{CDZ}.

Let $V$ be a nonempty intersection of the strongly convex balls used in the
proof of Lemma~\ref{lem:fixeddegree}. Join $o$ to a fixed point of $V$ by a
path, and continue it by the short geodesic to the initial point of a loop
in $\ev_0^{-1}V$. Conjugating the loop by this path gives a map
$\ev_0^{-1}V\to\Om$, and conjugating by the reverse of the fixed part gives
a homotopy inverse. As before, the homotopies are obtained by moving the
initial point within $V$ and contracting retraced arcs, and the increase of
length under these maps and homotopies is bounded uniformly over the
finitely many intersections. Applying the maps to cycles and bounding
chains, and using the homotopies to restore boundaries, we obtain \ref{P1}
and \ref{P2} for $\ev_0^{-1}V$, with possibly larger $D$ and $E$ and the
same $\chi$.

Now suppose that $Y=Y_1\cup Y_2$, where $Y_1$ and $Y_2$ are open, and that
$Y_1$, $Y_2$ and $Z=Y_1\cap Y_2$ have properties \ref{P1} and \ref{P2}
with the same $\chi$. Let $D_\cup$ and $E_\cup$ be the larger of the
respective constants for $Y_1$ and $Y_2$, and let $D_Z$ and $E_Z$ be those
for $Z$.

We first prove \ref{P1} for $Y$. Let a $j$-cycle below $a$ be homologous
to zero in $Y$. After subdivision we can write it as $c_1'+c_2'$, with
$c_i'$ in $Y_i$ and $\partial c_1'=b=-\partial c_2'$. Since $[b]$ is the
image of the given class under the Mayer--Vietoris boundary map, $b$ bounds
a chain $w$ in $Z$ below $a+D_Z$; for $j=0$ take $b=w=0$. By exactness, the
pair of classes of $c_1'-w$ and $c_2'+w$ comes from a single class in
$H_j(Z)$ under the two inclusions, with opposite signs. If either of these
classes is nonzero, \ref{P2} for the corresponding open set gives
\[
                       \chi j\le a+D_Z+E_\cup ,
\]
so by \ref{P2} for $Z$ we can choose a representative $v'$ of the common
preimage below $a+D_Z+E_\cup+E_Z+1$. If both classes are zero, take
$v'=0$. By \ref{P1}, the cycles $c_1'-w-v'$ and $c_2'+w+v'$ bound in their
respective open sets with a further increase of at most $D_\cup$. Adding
these chains and using the subdivision homotopy, we obtain \ref{P1} for
$Y$.

To prove \ref{P2}, let $\xi\in H_j(Y)$ with $j>0$. Represent its
Mayer--Vietoris boundary by a cycle below $\chi(j-1)+E_Z+1$. This cycle
bounds in both open sets. Choose bounding chains there with an increase of
at most $D_\cup$, and take their difference in the order that gives the
prescribed boundary class. The difference between $\xi$ and the class so
obtained comes from the two open sets, where representatives can be chosen
below $\chi j+E_\cup+1$. This proves the surjectivity assertion, since the
largest of these bounds is $\chi j+O(1)$.

Conversely, let a $j$-cycle lie below $a<\chi j-E'$, where
$E'>\max(E_Z+\chi,E_\cup+D_Z)$. Its connecting cycle lies below
$\chi(j-1)-E_Z$ and therefore bounds in $Z$. Choosing $w$ as above, we
obtain two cycles below $a+D_Z<\chi j-E_\cup$, whose classes are therefore
zero. This proves the vanishing assertion in \ref{P2}. For $j=0$ we omit
the connecting terms, and if the intersection is empty, the assertions
follow by taking direct sums.

Induction on the number of open sets now gives \ref{P1} and \ref{P2} for
$\Lam M$, because the intersection of the last set with the union of the
preceding ones is a union of fewer sets of the same form. Let
$i:M\to\Lam M$ be the inclusion of the constant loops. Since $\ev_0 i$ is
the identity, $1-i_*\ev_{0*}$ is a chain projection with kernel
$i_*C_*(M;k)$ that preserves every positive sublevel set, and its image is
naturally isomorphic to the relative chain complex at each level. Applying
this projection to representatives and bounding chains gives both
assertions for $(\Lam M,M)$.

Finally, we pass from $\ell$ to $F$. Since $\ell\le F$, the vanishing
assertion in \eqref{eq:slope} is immediate. For surjectivity, apply the
change of parameter in \eqref{eq:speed} with $\eta=1$ to the
representatives just obtained; this raises the required level by at most
one. For \eqref{eq:death}, apply the same change of parameter to a bounding
chain obtained for the length filtration, and add the prism of the homotopy
on its boundary. By \eqref{eq:speed} the prism stays in the original energy
sublevel set, and the constant loops remain fixed. Thus, if $D$ and $E$ are
the constants for the relative length filtration, we may take $D_p=D+1$
and $E_p=E+1$; the number $\chi_p=\mu/\lambda$ and its upper bound $C_1$
are unchanged. This completes the proof.
\end{proof}

\appendix
\section{Local homology of iterated closed geodesics}\label{sec:appendix}

In this appendix we prove the second assertion of Lemma~\ref{lem:local}.
We follow the iteration argument of Gromoll and Meyer
\cite[Theorem~3 and Corollary~1]{GM}; for the normal form and the
comparison of subdivisions see \cite[\S3]{OAI} and \cite[Lemmas~6.2--6.3
and Proposition~6.4]{CDZ}. With coefficients in a field of odd
characteristic, two additional possibilities have to be taken into
account: the negative bundle over a critical circle may be nonorientable,
and the characteristic may divide the multiplicity of the closed geodesic.
We therefore keep the whole circle of phases and pass to a double covering
of a neighborhood of a suitable iterate.

\begin{proof}[Proof of the second assertion of Lemma~\ref{lem:local}]
Fix an oriented prime closed geodesic $\gamma$. Let $\Pi_\gamma$ be the
linearized return map on the initial data of Jacobi fields along $\gamma$,
including the tangential data, and let $D_\gamma$ be the least common
multiple of the orders of those eigenvalues of $\Pi_\gamma$ that are roots
of unity. For a positive integer $l$ put $l_0=\gcd(l,D_\gamma)$ and
$r=l/l_0$. Then
\begin{equation}\label{eq:nullity}
                \ker(\Pi_\gamma^l-1)=\ker(\Pi_\gamma^{l_0}-1).
\end{equation}
Indeed, an eigenvalue $\xi$ satisfies $\xi^l=1$ if and only if its order
divides $l_0$. Since $z^l-1$ and $z^{l_0}-1$ both have simple roots over
$\mathbb C$, each corresponding Jordan block contributes exactly its
eigenspace to either kernel, and restricting to real initial data gives
\eqref{eq:nullity}. We shall therefore compare $\gamma^l$ with one of the
finitely many geodesics $\gamma^{l_0}$, $l_0\mid D_\gamma$.

For each such $l_0$ fix $N_{l_0}$ so large that
$(l_0\ell(\gamma)+1)/\sqrt{N_{l_0}}<\rho$. The corresponding polygon
sublevel sets are compact near the critical value of $\gamma^{l_0}$. The
circle of phases of $\gamma^{l_0}$ is isolated in $\Pol_{N_{l_0}}$, because
the critical polygons are smooth closed geodesics and, by our assumption,
there are only finitely many critical circles in any bounded interval of
positive lengths.

Recall that the kernel of the Hessian consists of the periodic Jacobi
fields. To see this, extend the variations of the vertices along each edge
by the Jacobi field with the given values at the endpoints. The first
variation is twice the sum, over the vertices, of the inner products of the
vertex variations with the differences between the incoming and outgoing
velocities. Linearizing at a geodesic, we obtain the corresponding
expression in terms of the jumps of the covariant derivatives of the Jacobi
fields. Since the vertex variations are arbitrary, the vanishing of these
jumps is precisely the periodic matching condition.

Now consider the subdivision with $rN_{l_0}$ vertices near $\gamma^l$. The
fixed point set of the cyclic shift by $N_{l_0}$ vertices consists of the
repeated polygons, and the restriction of the energy to this submanifold
is $r^2E_{N_{l_0}}$. With respect to an invariant metric, the gradient is
tangent to the fixed point set. At a critical point the mixed part of the
Hessian vanishes, since averaging over the cyclic group fixes the tangent
vectors and annihilates the normal vectors. By \eqref{eq:nullity}, every
periodic Jacobi field along $\gamma^l$ is obtained from one along
$\gamma^{l_0}$ by repetition and a change of parameter. Hence the Hessian
is nondegenerate in the normal directions.

For the whole critical level, choose $N$ divisible by all the integers
$rN_{l_0}$ that occur at this level and large enough for the construction
of Section~\ref{sec:comparison}. Passing from $rN_{l_0}$ to $N$ adds only
positive directions. Indeed, with the old vertices fixed, equal subdivision
of each short geodesic is a critical point with respect to the inserted
vertices, and the index form with fixed endpoints is positive definite
there, because a short geodesic segment has no conjugate points. The
assertion follows from the Morse lemma in the inserted vertices.

Consequently, over a tubular neighborhood of the circle of $\gamma^{l_0}$
we may introduce bundle coordinates in which the energy near the circle of
$\gamma^l$ takes the form
\begin{equation}\label{eq:split}
            r^2 E_{N_{l_0}}(z)-\|w_-\|^2+\|w_+\|^2 .
\end{equation}
We indicate how to choose these coordinates over the whole neighborhood.
The first derivative in the normal directions vanishes along the zero
section, so the remainder has the form $\langle A(z,v)v,v\rangle$, where
$A$ is smooth and self-adjoint and $A_0=A(z,0)$ is invertible after the
neighborhood has been shrunk. Put
\[
 J=\operatorname{sgn} A_0,\qquad
 B=|A_0|^{-1/2}A(z,v)|A_0|^{-1/2},\qquad
 U=(JB)^{1/2},
\]
where the last square root is defined by the power series at the identity.
Then $U^*J=JU$, and hence $U^*JU=B$. By the inverse function theorem,
$w=U|A_0|^{1/2}v$ is a change of coordinates near the zero section, and
decomposing $w$ according to the two eigenbundles of $J$ we obtain
\eqref{eq:split}. The positive bundle coming from the refinement is
identified with the pullback of its restriction to the zero section by
parallel translation along the normal rays.

For each $l_0\mid D_\gamma$ choose a negative gradient field of
$E_{N_{l_0}}$, cut off outside the interval under consideration, and keep
this field fixed. Lift it to the coordinates of \eqref{eq:split} by means
of metric connections, and prescribe the fiber equations
$\nabla_t w_-=w_-$ and $\nabla_t w_+=-w_+$. The energy then decreases
strictly off the critical circle. By means of a cutoff we can join this
field to a descending gradient field outside the neighborhood, since convex
combinations preserve strict decrease. This can be done in disjoint
neighborhoods of all the oriented critical circles at the given level.
Since we are now computing ordinary cohomology, this field may be chosen
independently of the one used for the trace.

We recall the following facts about index pairs \cite[Definition~4.1,
Lemma~4.7 and Theorem~4.10]{Sal}. For a fixed flow, an index pair
$(N,N^-)$ consists of a compact block and a compact exit set. The closure of
$N\setminus N^-$ isolates the invariant set, which lies in the interior of
$N\setminus N^-$. The set $N^-$ is positively invariant as long as the
orbit remains in $N$, and a forward orbit that leaves $N$ meets $N^-$
before leaving. The pointed quotients of two index pairs for the same
isolated invariant set have the same homotopy type.

In a small closed tube containing no other critical point, the circle is
the maximal invariant set. Indeed, on a complete orbit in the tube, the
forward and backward limit sets consist of critical points by strict
decrease, so both limiting energies equal the critical value. The same
argument applies in any finite covering of the tube.

We first compare two index pairs for the flow on the finer subdivision.
Put $f=E_N$ and let $V$ be the descending vector field constructed above.
Use $V$ in the construction and excision of \eqref{eq:lens}, and let
$\Phi$ be its time-one map. On $\{f=e\}$ we have
$df(V)<0$, and on $\{f\circ\Phi=b\}$ we have
\[
             d(f\circ\Phi)_z(V_z)=df_{\Phi z}(V_{\Phi z})<0 .
\]
Thus the first face is an entrance face and the second an exit face, also
at the corners, and every first forward exit passes through the second
face. Hence the local part of \eqref{eq:lens} is an index pair.

Applying the same construction to the fixed flow at $\gamma^{l_0}$, we
obtain an index pair $(P_{l_0},P_{l_0}^-)$ in an arbitrarily small tube.
Over $P_{l_0}$ take the product of the closed negative and positive disk
bundles in \eqref{eq:split}, with constant radii small enough for the
product to lie in the coordinate neighborhood. The base follows the fixed
flow, and
\[
       \frac{d}{dt}\|w_-\|^2=2\|w_-\|^2,\qquad
       \frac{d}{dt}\|w_+\|^2=-2\|w_+\|^2 .
\]
Hence the exit set consists of the part over $P_{l_0}^-$ together with the
negative sphere bundle. We have thus obtained a second index pair for the
same circle and the same flow on the finer subdivision. By the comparison
theorem, the two pointed quotients are homotopy equivalent. Contracting the
positive disks in the second pair, we are left with the pair
\begin{equation}\label{eq:disk}
 \left(D^-\big|_{P_{l_0}},\
       S^-\big|_{P_{l_0}}\ \cup\ D^-\big|_{P_{l_0}^-}\right).
\end{equation}
All the faces have collars, so relative cohomology agrees with the reduced
cohomology of the pointed quotient, with a disjoint base point added when
the exit set is empty.

The size of the neighborhood in \eqref{eq:split} may depend on $l$, so we
need a second comparison. For each $l_0$ fix a tube retracting onto the
circle of $\gamma^{l_0}$, its connected double covering, and one reference
pair of the form \eqref{eq:lens} in the tube. On the double covering of any
smaller concentric tube the negative bundle is orientable, since the
restriction of any orientation character of a circle to the subgroup of
index two is trivial. The homomorphism in cohomology induced by pulling
back \eqref{eq:disk} to the double covering is injective over $k$: its
composition with the transfer is multiplication by two, which is invertible
in $k$ \cite[\S3.G]{Hat}. By the relative Thom isomorphism, the groups on
the covering are those of the lifted pair $(P_{l_0},P_{l_0}^-)$, shifted by
the rank of the negative bundle; in rank zero the sphere bundle is empty
and there is no shift.

To compare this lifted pair with the lifted reference pair, choose one
cutoff supported in the fixed tube and equal to one near both compact
pairs. The lifted flow is then complete, and both pairs remain index pairs
for the same lifted circle. Applying the comparison theorem once more, we
see that the total dimension is bounded by that of the cohomology of the
lifted reference pair. Note that in neither comparison have we divided by
the multiplicity $l$.

The reference pair consists of a compact manifold with corners and a union
of some of its faces. It therefore has finite CW type, and the number of
cells in a lifted finite model bounds the total dimension of its cohomology
over every field. Adding the bounds for the two orientations, and taking
the maximum over the finitely many prime closed geodesics and the divisors
of the corresponding integers $D_\gamma$, we obtain the constant $C_0$ of
Lemma~\ref{lem:local}.
\end{proof}

\section*{AI use declaration}
ChatGPT  was used
for exploratory computations, proof development, and editorial assistance.
All mathematical arguments were checked by the authors.

\begingroup
\setlength{\parskip}{0pt}
\phantomsection

\endgroup

\par\medskip
\noindent\begin{minipage}{\textwidth}
\small\raggedright
\textsc{Zhiqi Chen}, School of Mathematics and Statistics, Guangdong
University of Technology, Guangzhou 510520, P.~R.~China.\par
\textit{E-mail}\quad
\href{mailto:chenzhiqi@nankai.edu.cn}{chenzhiqi@nankai.edu.cn}

\smallskip
\textsc{Shaoqiang Deng}, School of Mathematical Sciences and LPMC,
Nankai University, Tianjin 300071, P.~R.~China.\par
\textit{E-mail}\quad
\href{mailto:dengsq@nankai.edu.cn}{dengsq@nankai.edu.cn}

\smallskip
\textsc{Hui Zhang}, School of Mathematics, Southeast University,
Nanjing 211189, P.~R.~China.\par
\textit{E-mail}\quad
\href{mailto:huizhang@mail.nankai.edu.cn}{huizhang@mail.nankai.edu.cn}
\end{minipage}
\end{document}